\documentclass[11pt,reqno]{amsart}

\usepackage[margin=1in]{geometry}
\usepackage{amsmath,amssymb,amsthm,mathtools}
\DeclareMathOperator{\sgn}{sgn}
\usepackage{bm}
\usepackage{enumitem}
\usepackage{graphicx}
\usepackage{booktabs}
\usepackage{float}
\usepackage{xcolor}
\graphicspath{{images/}{./}}
\usepackage{hyperref}
\hypersetup{colorlinks=true,linkcolor=blue!55!black,citecolor=green!45!black,urlcolor=blue!55!black}
\usepackage{newunicodechar}
\newunicodechar{⩽}{\ensuremath{\leqslant}}
\newunicodechar{⩾}{\ensuremath{\geqslant}}

\theoremstyle{plain}
\newtheorem{theorem}{Theorem}[section]
\newtheorem{lemma}[theorem]{Lemma}
\newtheorem{proposition}[theorem]{Proposition}

\theoremstyle{definition}
\newtheorem{definition}[theorem]{Definition}

\theoremstyle{remark}
\newtheorem{remark}[theorem]{Remark}

\theoremstyle{plain}
\newtheorem{thm}[theorem]{Theorem}

\theoremstyle{definition}
\newtheorem{defn}[theorem]{Definition}
\newtheorem{ex}[theorem]{Example}
\theoremstyle{remark}
\newtheorem{rem}[theorem]{Remark}
\newcommand{\bR}{\mathbb{R}}
\newcommand{\bP}{\mathbb{P}}
\newcommand{\bE}{\mathbb{E}}

\newcommand{\cl}[1]{\mathcal{#1}}
\newcommand{\cD}{\mathcal{D}}
\newcommand{\cH}{\mathcal{H}}
\newcommand{\cF}{\mathcal{F}}
\newcommand{\cG}{\mathcal{G}}
\newcommand{\cS}{\mathcal{S}}

\newcommand{\cO}{\mathcal{O}}

\newcommand{\HS}{\mathrm{HS}}
\newcommand{\Tr}{\operatorname{Tr}}
\newcommand{\diag}{\operatorname{diag}}
\newcommand{\val}{\operatorname{val}}
\newcommand{\norm}[1]{\left\lVert#1\right\rVert}
\newcommand{\abs}[1]{\left\lvert#1\right\rvert}
\newcommand{\ip}[2]{\left\langle#1,#2\right\rangle}
\newcommand{\one}{\mathbf 1}

\begin{document}

\title[A maximum likelihood estimator for censored Markov data]{A Maximum Likelihood
Estimator for the Generator of a Continuous Time Markov Process with
Censored Data of Endpoint-Only Observations}

\author{Dipanwita Bose}
\address{Department of Mathematics, University of Houston, Houston, TX, USA}
\email{dipanwitabose113@gmail.com and dbose2@cougarnet.uh.edu}

\author{Bernhard G.\ Bodmann}\thanks{The research of both authors was supported by the National Science Foundation grant DMS-2308152.}
\address{Department of Mathematics, University of Houston, Houston, TX, USA}
\email{bgb@central.uh.edu}


\begin{abstract}
A dynamical system may be described either by its sample path realizations or by its infinitesimal generator acting on a suitable function space. We develop an operator-theoretic framework for reconstructing the generator of a continuous-time Markov process via a maximum likelihood estimator within a
Dirac-operator based formulation on an extended state space containing vertices and edges of a directed graph. The approach combines classical likelihood theory for fully observed paths with a variational formulation for severely censored data, where only endpoint observations are available. In the fully observed regime, the likelihood reduces to the classical sojourn-jump form and admits an estimator whose existence is re-established using techniques from operator theory. In the endpoint-only regime, we show that the unregularized likelihood can fail to attain a maximum, and we introduce a Dirac-operator based regularization of the infinitesimal generator including a restriction to transitions that respect graph connectivity. The resulting estimator is implemented using operator-norm bounds and matrix function techniques. Numerical experiments on a synthetic logistic birth and death model illustrate the theory and the recovery of generators from censored observations.
\end{abstract}

\maketitle

\section{Introduction}

Maximum likelihood estimation for finite-state continuous-time Markov chains is classical
in the fully observed regime. When complete trajectories are observed, or equivalently when
sojourn times and jump counts are available as sufficient statistics, the likelihood admits a
closed-form expression and the estimator of the off-diagonal rates is given by the ratio of
transition counts to occupation times. This result goes back to the seminal work of
Albert \cite{albert1962} and is now standard material in the theory of Markov chains and
pure-jump processes, see, for example, Norris \cite{norris1997} and Anderson
\cite{Anderson1991}.

When the process is not fully observed, likelihood-based inference becomes
more delicate. In many applications, the chain is observed only at discrete times or through
partial summaries, leading to missing or latent information about paths. A broad literature addresses this
setting using uniformization, EM algorithms, and simulation-based approaches such as MCMC,
see, for instance, Bladt and S{\o}rensen \cite{BladtSorensen2005} and the endpoint-conditioned
analyses of Hobolth and Jensen \cite{HobolthJensen2011}; for EM and simulation-based inference
in latent-state models more generally, see Capp{\'e} et al. \cite{cappe2005inference}.
Closely related is the matrix embedding problem, which asks whether
an empirical transition matrix can be represented as the exponential of a generator. Even in
finite dimensions, a Markov matrix may admit several generators or none at all, and the set of
embeddable matrices has an intricate boundary
\cite{Casanellas2023,BaakeSumner2024}. Both features bear on the estimation problem studied
below, where the likelihood is a function of the generator rather than of the transition matrix.

In this work, we develop an operator-theoretic and computational framework for studying
maximum likelihood estimation of stochastic dynamics on directed graphs. Our main results
concern estimating the generator of a continuous-time Markov chain when only severely censored data of
realizations is available, that is, beginning and endpoint data of trajectories.\\
From a computational perspective, likelihood optimization for continuous-time Markov chains
relies heavily on evaluating matrix exponentials and their action on vectors. Efficient and
stable numerical methods for these tasks are well developed, see Sidje \cite{Sidje1998},
Higham \cite{Higham2008}, and Al-Mohy and Higham \cite{AlMohyHigham2011}. At the same time,
there has been growing interest in incorporating graph geometry and operator-theoretic
structure into models of dynamics on networks. Dirac operators, graph Laplacians, and related
spectral constructions provide natural ways to encode locality and incidence relations
between vertices and edges \cite{Knill2013}, with applications ranging from signal processing on
graphs to network dynamics \cite{Calmon2022,bianconi2021topological}.

When sufficient statistics are available, we establish the existence and structure of the
maximum likelihood estimator through the infinitesimal generator formalism, recovering the
classical result of Albert \cite{albert1962} by an operator-theoretic argument that we believe
is of independent interest. The censored setting behaves differently. As a first step there, we
identify an endpoint-only data configuration for which no likelihood maximizer exists. This
nonattainment is intrinsic rather than a numerical artifact, and we prove that a suitable
regularization restores existence of an estimator.

Our formulation uses a path-space Koopman embedding in an operator-theoretic setting inspired by
Arveson's work on operator systems \cite{arveson1969subalgebras}, combined with a Dirac-operator based representation of the generator that turns
the maximization into an optimization for a convenient $\ell^1$-type norm rather than an operator
norm. This representation, built from the incidence Dirac operator, is analogous to the modulation
constructions of time--frequency analysis on graph signals
\cite{shuman2016vertexfrequencyanalysisgraphs}, where windowed transforms and dictionaries
identify and exploit structure in signals on weighted graphs; a corresponding Fourier analysis for
time-varying graph signals is developed in \cite{loukas2016frequencyanalysistemporalgraph}.
Related graph scattering transformations and their stability properties are
developed in \cite{Gama2019DiffusionST,gama2019stabilitygraphscatteringtransforms}. The Dirac
operator encodes the geometric relations between vertices and
edges, giving an algebraic framework for operators on graphs that respect the incidence structure
\cite{Knill2013,Calmon2022}.

In the absence of sufficient statistics, we recast the estimation problem in the language of single
operator theory, close in spirit to the study of reflexive and quasitriangular operator algebras
(Davidson \cite{davidson1988nest}, Arveson \cite{arveson1984ten}). Here the incidence Dirac operator
together with the eigenfunction multipliers yields a frame for the graph-supported operators, and we
bound a regularization based on the operator norm on $\ell^1$ of an extended state space by a
weighted $\ell^1$ penalty on the Dirac frame coefficients, in the spirit of
\cite{tibshirani1996lasso,chen2001atomic}. This regularization restores existence of the estimator.
The requirement that the recovered rates be non-negative, which is what makes the estimate the
generator of a continuous-time Markov process, is characterized by Kato's inequality (Simon
\cite{simon1977}): off-diagonal non-negativity of an operator is equivalent to positivity
preservation of the semigroup it generates. Together with the graph-supported operator constraints, this yields a well-posed constrained
estimation problem and a stability bound for the predicted kernel.

Casting the regularized estimation problem as a constrained optimization over frame coefficients for
the generator also invites an interpretation through frame and time--frequency methods, in
particular the diffusion-wavelet constructions of Coifman and Maggioni
\cite{coifman2006diffusion} and the theory of frames and Gabor multipliers
\cite{christensen2016frames,feichtinger2003gabormultipliers,dorfler2010gabormult}, in which the tools
of signal processing, adapted Fourier and wavelet analysis are lifted to graphs and manifolds. This
viewpoint supplies minimization principles grounded in Kato-type inequalities and operator-norm
bounds, yielding existence of minimizers and quantitative stability under perturbations.

Numerical experiments on a synthetic logistic birth--death model with endpoint data illustrate
the theoretical developments in Section~\ref{sec-numerics}. The computations produce stable
generator estimates under severe censoring and compare the recovered transition kernels with the
reference kernels. Specifically, we evaluate the framework on an augmented state space $\Gamma$
where the dynamics are governed by a logistic growth model. The Dirac-frame and $\ell^1$-type
regularization recover transition rates while maintaining the structural properties of a Markov
generator.\\
The remainder of the paper is organized as follows. Section~3 develops the path-space embedding and shows how the classical likelihood for fully observed trajectories is recovered from the Markov semigroup and its sufficient statistics. Section~4 turns to endpoint-only observations, derives the corresponding likelihood and its operator representation, and studies the need for regularization in the censored setting. Section~5 introduces the Dirac-based Parseval frame for graph-supported operators, defines the weighted frame regularizer, relates positivity of the semigroup to Kato's inequality, and proves existence for the resulting constrained estimation problem. Section~6 establishes a stability bound for the transition kernel in terms of perturbations of the generator and the frame regularizer. Section~7 applies the construction to a logistic birth and death model on the augmented vertex-edge state space and numerically verifies the frame identities, generator constraints, regularization bounds, and kernel stability. Section~8 concludes the paper and records directions for further study.
Overall, this study combines stochastic processes, operator theory, and optimization in a
framework for maximum likelihood estimation on graphs. It provides both theoretical
foundations and computational pathways for addressing censored inference problems, and opens
avenues for future research in high-dimensional stochastic modeling, regularized estimation, and
graph-based learning for dynamical systems.

\section{Preliminaries}
\label{sec-prelim}

We consider continuous-time Markov chains whose state space is built from a finite simple directed
graph, so that the stochastic dynamics are constrained by an underlying combinatorial structure and
transitions follow adjacency in the graph. Vertices and edges both matter here, and we treat them on
an equal footing by working on the enlarged state space formed from their union. Central to what
follows is the incidence Dirac operator, which has appeared in recent work in topological and
geometric signal processing and on network dynamics
\cite{bianconi2021topological,Calmon2022,calmon2022dirac}.

\begin{defn}
Let $\Gamma=(V,E)$ be a finite simple graph. Its incidence matrix $B$ is the $\abs V\times\abs E$ matrix
with entries
\[
[B]_{i,j}= \begin{cases}
+1 & \text{edge } j \text{ ends at vertex } i,\\
-1 & \text{edge } j \text{ starts at vertex } i,\\
0 & \text{otherwise,}
\end{cases}
\]
and the incidence Dirac operator is
\[
\cD=\begin{pmatrix}0 & B \\ B^{*} & 0\end{pmatrix}.
\]
\end{defn}

\begin{defn}[Augmented state space]
For a finite connected simple graph, the \emph{augmented state space} is the disjoint union
$\Gamma=V\cup E$, treated as a single finite set of states.
\end{defn}

Functions on $\Gamma$ are viewed as elements of $\ell^p(\Gamma)$ with the usual $p$-norm. Vertices
and edges are thereby treated uniformly as states, and the block structure of $\cD$ on
$\ell^2(\Gamma)$ records the incidence relations between them. The cases $p=1,2,\infty$ will be the
relevant ones below.

\begin{defn}[Infinitesimal generator {\cite{norris1997,Anderson1991}}]
Let $X=(X_t)_{t\ge 0}$ be a continuous-time Markov chain on a finite state space with transition
semigroup $\{P(t)\}_{t \ge 0}$. Its generator is
\[
Q = \lim_{dt\to 0^+} \frac{P(dt)-I}{dt},
\]
whenever the limit exists.
\end{defn}

Write $Q_{ij}=q_{ij}$. Since $P(t)$ is stochastic, $Q$ satisfies the standard conditions
\cite{norris1997}. Every row sum vanishes, $\sum_{j} q_{ij}=0$, the off-diagonal entries are
nonnegative for $i\neq j$, and the diagonal entries are $q_{ii}=-\sum_{j\neq i}q_{ij}\le 0$.

\begin{rem}[Probabilistic interpretation {\cite{Anderson1991}}]
For $i\neq j$, the entry $q_{ij}$ is the instantaneous rate of jumping from $i$ to $j$, and
$-q_{ii}$ is the total rate of leaving $i$.
\end{rem}

The Kolmogorov
forward equation $\tfrac{d}{dt}P(t)=P(t)Q$ with $P(0)=I$ has  the matrix
exponential $P(t)=e^{tQ}$ \cite{norris1997,Higham2008} as its unique solution. On the augmented state space
$\Gamma=V\cup E$ both $Q$ and $P(t)$ act on $\ell^p(\Gamma)$, which is what lets the stochastic
dynamics interact directly with the graph-based operators above.
\section{Maximum likelihood estimates for sufficient statistics}
\label{sec:suff}

In this section we determine the maximum likelihood estimate of $Q$ when
full information about the process is available. The resulting estimator
reproduces the classical result of Albert \cite{albert1962}. We first
introduce a path-space representation that will also be used later for
censored observations. Let $\Gamma$ be the finite augmented state space
defined above and let $\cH=\ell^2(\Gamma)$ with its usual inner product
and canonical basis $\delta_\alpha$, $\alpha\in\Gamma$. Throughout we use the convention
$P_{ij}(t)=\bP(X_t=j\mid X_0=i)$ and $P_t=e^{tQ}$.
Probability distributions are row vectors, so $\rho_t=\rho_0P_t$,
while functions are column vectors and
\[
(P_tf)(i)=\sum_jP_{ij}(t)f(j)
=\bE[f(X_t)\mid X_0=i].
\]
Thus $\rho_0$ is invariant when $\rho_0P_t=\rho_0$ for every $t\ge0$
\cite{norris1997,Anderson1991}.

When $\rho_0$ is invariant, we pass to a stationary two-sided version
$X=(X_t)_{t\in\bR}$ on $\Omega=D(\bR,\Gamma)$ and denote its stationary
path law by $\bP$. The existence of such stationary realizations is
standard in the theory of stationary and Markov processes
\cite{Doob1953,kallenberg1997foundations}. The two-sided realization is
used only to construct the path-space operators below. The Markov
semigroup $P_t=e^{tQ}$ continues to be used only for $t\ge0$.

For $s\ge0$, define
\[
(\tau_s\omega)(t)=\omega(t+s)
\]
and
\[
(U_sF)(\omega)=F(\tau_s\omega).
\]
These are the Koopman operators associated with the time shifts
\cite{Koopman1931,EisnerEtAl2015}. Since the stationary path law is
shift invariant,
\[
\norm{U_sF}_{L^2(\Omega,\bP)}
=
\norm{F}_{L^2(\Omega,\bP)}.
\]
Each $\tau_s$ is invertible on the two-sided path space, with inverse
$\tau_{-s}$, so each $U_s$ is unitary. Moreover,
\[
U_{s+t}=U_sU_t,\qquad U_0=I,
\]
for $s,t\ge0$. Hence $(U_s)_{s\ge0}$ is a semigroup of unitary
operators, namely the nonnegative-time restriction of the two-sided
Koopman unitary group. This is the unitary semigroup on the dilation
space used below. Strong continuity follows from stochastic continuity
of the finite-state continuous-time Markov chain and the standard
Koopman representation argument
\cite{norris1997,EthierKurtz,EisnerEtAl2015}.

\begin{rem}
Under stationarity the same measure-preserving property gives
\[
\norm{U_sF}_{L^p(\Omega,\bP)}
=
\norm{F}_{L^p(\Omega,\bP)}
\]
for $1\le p\le\infty$ and $s\ge0$
\cite{EisnerEtAl2015}.
\end{rem}

If $\pi$ is invariant, then $P_s$ is a contraction on $L^p(\pi)$ for
$1\le p\le\infty$ \cite{norris1997,EthierKurtz}. For $p=2$,
Jensen's inequality gives
\[
\sum_i\pi(i)|P_sf(i)|^2
\le
\sum_{i,j}\pi(i)P_{ij}(s)|f(j)|^2
=
\sum_j\pi(j)|f(j)|^2.
\]
The cases $p=1$ and $p=\infty$ follow from positivity, mass preservation,
and invariance. The remaining cases follow by interpolation. Since
$\Gamma$ is finite, $Q$ is bounded, so $P_s=e^{sQ}$ is uniformly
continuous and in particular strongly continuous \cite{engel2000one}.

\begin{defn}[State-space multiplication operators]
For $f\in\ell^\infty(\Gamma)$ define $M_f:\cH\to\cH$ by
\[
(M_fa)(\alpha)=f(\alpha)a(\alpha).
\]
Then $\norm{M_f}=\norm{f}_\infty$, and $f\mapsto M_f$ is a
$*$-representation of $\ell^\infty(\Gamma)$ on $\ell^2(\Gamma)$
\cite{kadison1983fundamentals,reedsimon1}.
\end{defn}

\begin{defn}[Path-space multiplication operators]
For $f\in\ell^\infty(\Gamma)$ define
$\sigma(f):L^2(\Omega,\bP)\to L^2(\Omega,\bP)$ by
\[
(\sigma(f)\Phi)(\omega)
=
f(X_0(\omega))\Phi(\omega).
\]
Then $\norm{\sigma(f)}\le\norm{f}_\infty$, and $\sigma$ is a
$*$-representation of $\ell^\infty(\Gamma)$ on $L^2(\Omega,\bP)$
\cite{kadison1983fundamentals,reedsimon1}.
\end{defn}

The construction below uses the Koopman representation of the stationary
Markov process together with a compression from path space to state
space. The operator-theoretic viewpoint is related to dilation and
compression methods in operator theory \cite{arveson1984ten}. The
identity needed here is proved directly.

\begin{thm}[Intertwining and moment identities via Koopman isometry]
\label{thm:intertwine}
Let $\rho_0$ be invariant for $P_t$ and suppose
$\rho_0(\alpha)>0$ for every $\alpha\in\Gamma$. Then there is an
isometry
\[
V:\ell^2(\Gamma)\to L^2(\Omega,\bP)
\]
such that, for every $n\ge1$, $s_1,\dots,s_n\ge0$, and real
$f_0,\dots,f_n\in\ell^\infty(\Gamma)$,
\begin{equation}\label{eq:intertwine}
\begin{aligned}
&V^*\sigma(f_0)U_{s_1}\sigma(f_1)U_{s_2}\cdots
\sigma(f_{n-1})U_{s_n}\sigma(f_n)V M_{\sqrt{\rho_0}}=
M_{\sqrt{\rho_0}}M_{f_0}P_{s_1}M_{f_1}P_{s_2}\cdots
M_{f_{n-1}}P_{s_n}M_{f_n}.
\end{aligned}
\end{equation}
Here $\sqrt{\rho_0}$ denotes the function
$\alpha\mapsto\sqrt{\rho_0(\alpha)}$.

Moreover, writing $\one$ for the all-ones column vector, setting
$t_0=0$, and defining $t_k=t_{k-1}+s_k$, we have
\begin{equation}\label{eq:moment}
\rho_0M_{f_0}P_{s_1}M_{f_1}\cdots
P_{s_n}M_{f_n}\one
=
\bE_{\rho_0}
[f_0(X_{t_0})\cdots f_n(X_{t_n})].
\end{equation}
\end{thm}

\begin{proof}
Define
\[
(Va)(\omega)
=
\frac{a(X_0(\omega))}
{\sqrt{\rho_0(X_0(\omega))}}.
\]
Since $X_0$ has distribution $\rho_0$,
\[
\norm{Va}_{L^2(\Omega,\bP)}^2
=
\sum_{\alpha\in\Gamma}
\frac{|a(\alpha)|^2}{\rho_0(\alpha)}
\bP(X_0=\alpha)
=
\sum_{\alpha\in\Gamma}|a(\alpha)|^2
=
\norm{a}_{\ell^2(\Gamma)}^2.
\]
Thus $V$ is an isometry. Moreover,
$
VM_f=\sigma(f)V,
$
since both sides send $a$ to
$
\frac{f(X_0)a(X_0)}
{\sqrt{\rho_0(X_0)}}
$. For $F\in L^2(\Omega,\bP)$, the adjoint of $V$ is
\[
(V^*F)(\alpha)
=
\sqrt{\rho_0(\alpha)}
\,\bE[F\mid X_0=\alpha].
\]
Indeed,
\[
\begin{aligned}
\langle Va,F\rangle_{L^2(\Omega,\bP)}
&=
\sum_{\alpha\in\Gamma}
\frac{a(\alpha)}{\sqrt{\rho_0(\alpha)}}
\bE[F\one_{\{X_0=\alpha\}}]
\\
&=
\sum_{\alpha\in\Gamma}
a(\alpha)\sqrt{\rho_0(\alpha)}
\bE[F\mid X_0=\alpha],
\end{aligned}
\]
which gives the formula for $V^*$. Let $t_k=s_1+\cdots+s_k$. For $a\in\ell^2(\Gamma)$,
$
V M_{\sqrt{\rho_0}}a=a(X_0).
$ Therefore
\[
\sigma(f_0)U_{s_1}\sigma(f_1)U_{s_2}\cdots
\sigma(f_{n-1})U_{s_n}\sigma(f_n)
V M_{\sqrt{\rho_0}}a =
f_0(X_0)f_1(X_{t_1})\cdots
f_n(X_{t_n})a(X_{t_n}).
\]
By the Markov property
\cite{norris1997,Anderson1991},
\[
\bE[
f_n(X_{t_n})a(X_{t_n})
\mid\cF_{t_{n-1}}]
=
[P_{s_n}M_{f_n}a](X_{t_{n-1}}).
\]
Multiplying by $f_{n-1}(X_{t_{n-1}})$ and conditioning once more gives
\[
\bE[
f_{n-1}(X_{t_{n-1}})
[P_{s_n}M_{f_n}a](X_{t_{n-1}})
\mid\cF_{t_{n-2}}]
=
[P_{s_{n-1}}M_{f_{n-1}}
P_{s_n}M_{f_n}a](X_{t_{n-2}})
\]
Continuing in this way to $t_0$ yields
\[
\bE[
f_0(X_0)f_1(X_{t_1})\cdots
f_n(X_{t_n})a(X_{t_n})
\mid X_0=\alpha]
=
[M_{f_0}P_{s_1}M_{f_1}\cdots
P_{s_n}M_{f_n}a](\alpha)
\]
Applying $V^*$ gives
\[
V^*\sigma(f_0)U_{s_1}\sigma(f_1)\cdots
U_{s_n}\sigma(f_n)V M_{\sqrt{\rho_0}}a
=
M_{\sqrt{\rho_0}}
M_{f_0}P_{s_1}M_{f_1}\cdots
P_{s_n}M_{f_n}a
\]
Since this holds for every $a\in\ell^2(\Gamma)$,
\eqref{eq:intertwine} follows.

Finally, taking $a=\one$ in the conditional-expectation identity and
averaging over $X_0\sim\rho_0$ gives
\[
\begin{aligned}
\bE_{\rho_0}
[f_0(X_{t_0})\cdots f_n(X_{t_n})]
&=
\sum_{\alpha\in\Gamma}
\rho_0(\alpha)
[M_{f_0}P_{s_1}M_{f_1}\cdots
P_{s_n}M_{f_n}\one](\alpha)
\\
&=
\rho_0M_{f_0}P_{s_1}M_{f_1}\cdots
P_{s_n}M_{f_n}\one.
\end{aligned}
\]
This proves \eqref{eq:moment}.
\end{proof}

\begin{rem}
We distinguish a random start drawn from a fixed row probability vector
$\rho_0$ and a conditioned start $X_0=x_0$. In the conditioned case the
initial factor $\rho_0(x_0)$ is constant with respect to $Q$
\cite{albert1962,norris1997}.
\end{rem}
\begin{thm}
\label{thm:fulllik}
Let $X=(X_t)_{t\ge0}$ be a CTMC on a finite state space $\Gamma$ with
generator $Q$ and initial row probability vector $\rho_0$. Suppose $N$
independent realizations have endpoints $(a_n,b_n)$ observed at times
$T_n>0$. Then
\[
L(Q)
=
\prod_{n=1}^N
\rho_0(a_n)[e^{T_nQ}]_{a_nb_n},
\]
and
\[
\ell(Q)
=
\sum_{n=1}^N\log\rho_0(a_n)
+
\sum_{n=1}^N\log[e^{T_nQ}]_{a_nb_n}.
\]
For a stationary start, $\rho_0=\rho_Q$ with
$\rho_QQ=0$ and $\rho_Q\one=1$, hence
\[
\ell(Q)
=
\sum_{n=1}^N\log\rho_Q(a_n)
+
\sum_{n=1}^N\log[e^{T_nQ}]_{a_nb_n}.
\]
\end{thm}

\begin{proof}
By independence and the Markov transition law
\cite{norris1997,Anderson1991},
\[
L(Q)
=
\prod_n\bP(X_0=a_n,X_{T_n}=b_n).
\]
Since
\[
\bP(X_0=a,X_T=b)
=
\rho_0(a)[e^{TQ}]_{ab},
\]
the first statement follows. The stationary case follows by taking
$\rho_0=\rho_Q$.
\end{proof}

\subsection{From discrete skeletons to the classical estimator}
\label{subsec:discrete-to-continuous}

The likelihood of a completely observed finite-state continuous-time
Markov chain is determined by its jump counts and occupation times
\cite{albert1962,norris1997,Anderson1991}. We recover this form from a
discrete skeleton.

Let $T>0$, $\Delta=T/R$, and let $X$ be observed on $[0,T]$ with
$X_0=x_0\sim\rho_0$. By the Markov property
\cite{norris1997},
\[
\log L_R(Q;X)
=
\log\rho_0(x_0)
+
\sum_{r<R}
\log[e^{\Delta Q}]_{X_{r\Delta},X_{(r+1)\Delta}}.
\]
Let $N_{ij}$ be the number of jumps $i\to j$,
$N=\sum_{i\ne j}N_{ij}$, and
\[
A_i=\int_0^T\one_{\{X(t)=i\}}dt.
\]

\begin{proposition}[Skeleton limit]
\label{prop:skeleton}
As $\Delta\to0$,
\[
\ell_R^{\mathrm{norm}}(Q;X)
=
\log L_R(Q;X)-N\log\Delta
=
\log\rho_0(x_0)
+
\sum_{i\ne j}N_{ij}\log q_{ij}
+
\sum_iq_{ii}A_i
+
o(1),
\]
with value $-\infty$ when an observed jump has $q_{ij}=0$.
\end{proposition}

\begin{proof}
Let
$\mathcal I_i=\{r:X_{r\Delta}=X_{(r+1)\Delta}=i\}$ and
$\mathcal J_{ij}=\{r:X_{r\Delta}=i,\ X_{(r+1)\Delta}=j\}$.
For a finite-state CTMC, the probability of two or more jumps in an
interval of length $\Delta$ is $\cl O(\Delta^2)$
\cite{norris1997}. The matrix exponential expansion
\cite{Higham2008} gives
\[
[e^{\Delta Q}]_{ii}
=
1+\Delta q_{ii}+\cl O(\Delta^2),
\qquad
[e^{\Delta Q}]_{ij}
=
\Delta q_{ij}+\cl O(\Delta^2)
\]
for $i\ne j$. Hence
\[
\sum_{r\in\mathcal I_i}
\log[e^{\Delta Q}]_{ii}
=
q_{ii}\sum_{r\in\mathcal I_i}\Delta
+
\cl O(\Delta)
\longrightarrow
q_{ii}A_i.
\]
For $r\in\mathcal J_{ij}$ and $q_{ij}>0$,
\[
\log[e^{\Delta Q}]_{ij}
=
\log\Delta+\log q_{ij}+o(1).
\]
Once $\Delta$ separates the jump times,
$\#\mathcal J_{ij}=N_{ij}$, so the jump terms give
\[
N\log\Delta
+
\sum_{i\ne j}N_{ij}\log q_{ij}
+
o(1).
\]
Combining the two parts proves the claim.
\end{proof}

\begin{remark}[Time averages of the embedded process]
\label{rem:timeaverage}
Since
\[
(U_t\sigma(\delta_i)\one)(\omega)
=
\one_{\{X_t(\omega)=i\}},
\]
we have
\[
A_i
=
\int_0^T U_t\sigma(\delta_i)\one\,dt,
\qquad
\bE_{\rho_0}[A_i]
=
\int_0^T(\rho_0P_t)(i)\,dt,
\]
by Fubini's theorem and the Markov transition law
\cite{norris1997}. The jump counts arise from
\[
\one_{\{X_{r\Delta}=i\}}
\one_{\{X_{(r+1)\Delta}=j\}}
=
(U_{r\Delta}\sigma(\delta_i)\one)
(U_{(r+1)\Delta}\sigma(\delta_j)\one),
\]
summed over the skeleton and passed to the limit as above.
\end{remark}

\begin{thm}[Albert's estimator from the embedding]
\label{thm:albert}
Let $X^{(1)},\dots,X^{(K)}$ be independent fully observed paths with
aggregated statistics $A_i^{(K)}$, $N_{ij}^{(K)}$, and assume
$A_i^{(K)}>0$ for all $i$. Subject to $q_{ij}\ge0$ for $i\ne j$ and
$\sum_jq_{ij}=0$, every maximizer satisfies
\[
\widehat q_{ij}
=
\frac{N_{ij}^{(K)}}{A_i^{(K)}}
\quad (i\ne j),
\qquad
\widehat q_{ii}
=
-\sum_{j\ne i}\widehat q_{ij}.
\]
\end{thm}

\begin{proof}
The complete-path likelihood has the classical sojourn-jump form
\cite{albert1962,norris1997,Anderson1991}. By
Proposition~\ref{prop:skeleton}, up to a constant independent of $Q$,
\[
\log L_K(Q)
=
\sum_i\ell_i(q_{i\cdot}),
\qquad
\ell_i(q_{i\cdot})
=
\sum_{j\ne i}N_{ij}^{(K)}\log q_{ij}
-
A_i^{(K)}\sum_{j\ne i}q_{ij}.
\]
For $q_{ij}>0$,
\[
\partial_{q_{ij}}\ell_i
=
\frac{N_{ij}^{(K)}}{q_{ij}}
-
A_i^{(K)},
\qquad
\partial_{q_{ij}}^2\ell_i
=
-\frac{N_{ij}^{(K)}}{q_{ij}^2}
\le0.
\]
If $N_{ij}^{(K)}>0$, the maximum is at
$q_{ij}=N_{ij}^{(K)}/A_i^{(K)}$. If $N_{ij}^{(K)}=0$, then
$\partial_{q_{ij}}\ell_i=-A_i^{(K)}<0$, so the maximum occurs at
$q_{ij}=0$. Conservativity fixes the diagonal.
\end{proof}

\begin{remark}[Relation to Arveson's construction]
\label{rem:arveson}
The use of compression is inspired by operator-theoretic constructions in
\cite{arveson1984ten}, but the path-space representation here is the
Koopman representation of the stationary process
\cite{Koopman1931,EisnerEtAl2015}. The unitary property of $U_s$ follows
from stationarity and does not require reversibility. If $\pi$ is invariant
and $\Pi=\operatorname{diag}(\pi)$, write
\[
Q^\dagger
=
\Pi^{-1}Q^\top\Pi,
\qquad
(Q^\dagger)_{ij}
=
\frac{\pi_jq_{ji}}{\pi_i}
\]
for the adjoint on $L^2(\Gamma,\pi)$. Detailed balance is equivalent to
$Q=Q^\dagger$, and for an irreducible stationary CTMC this is equivalent
to reversibility \cite{norris1997,Anderson1991,kelly1979}.
\end{remark}
\section{Maximum likelihood estimates when sufficient statistics are not known}
\label{sec-endpoint}

We now consider continuous-time Markov chains observed under a more general
\emph{unconditioned-start} regime, where the initial state is random and drawn from a distribution
$\rho_0$ on the finite state space $\Gamma$. This setting is standard in applications and contrasts with
the conditional-start framework, where the initial state is fixed and known \cite{norris1997,albert1962}.
Allowing a random initial state introduces an additional structural component into the likelihood, as
inference must account for both the generator $Q$ and the distribution of $X_0$. A particularly important
special case arises when $\rho_0$ is chosen to be the stationary distribution $\rho_Q$, characterized by
$\rho_Q^\top Q = 0$ and $\rho_Q^\top \one = 1$. Stationary-start models are common in long-run equilibrium
systems and play a central role in our analysis.

The primary objective of this section is to derive and analyze the likelihood when observations consist
only of endpoint pairs $(X_0,X_T)$. Although the probabilistic form of this likelihood is elementary and
involves entries of the semigroup $e^{TQ}$, its operator-theoretic representation provides a compact and
conceptually transparent description. Specifically, endpoint probabilities admit a natural realization as expectations on path space.
Using a path-space evaluation embedding and Koopman time shifts, endpoint likelihoods can be
expressed in terms of evaluation observables. This representation places endpoint-only inference within the same
structural framework as full-path likelihoods, while avoiding explicit reference to unobserved
trajectories.

We begin by presenting the probabilistic form of the endpoint-only likelihood under both fixed and
stationary initial laws. We then reformulate these expressions using the path-space representation
viewpoint, which is in the spirit of the semigroup and functional-analytic approach to Markov
processes \cite{EthierKurtz,engel2000one} and of the functional-integration viewpoint on Markov
semigroups in \cite{simon2005functional}. This perspective will be essential in later sections for gradient computations
and regularized optimization under severe data censoring.

\begin{defn}[Endpoint cylinder observable]
For $a,b\in\Gamma$ define $H_{a,b}(\omega)\coloneqq \one_{\{X_0(\omega)=a\}}\one_{\{X_T(\omega)=b\}}$.
\end{defn}

\begin{thm}[Endpoint-only likelihood and path-space compression]
\label{thm:endpoint}
Let $X=(X_t)_{t\ge0}$ be a CTMC on a finite state space $\Gamma$ with generator $Q$ and initial
distribution $\rho_0\in\Delta(\Gamma)$. Suppose $N$ independent realizations are observed only through
their endpoints $(a_n,b_n)$ at times $T_n>0$. Let $\Omega$ be the path space, $U_T$ the time-shift on
$L^2(\Omega)$, $\sigma(f)$ multiplication by $f(X_0)$, and $V:\ell^2(\Gamma)\to L^2(\Omega)$ the Koopman
isometry. Then
\[
\rho_0(a)\,[e^{TQ}]_{ab}
=
\big\langle
\sigma(\delta_b)\,U_T\,\sigma(\delta_a)\,V\rho_0,\,
V\one
\big\rangle_{L^2(\Omega)}.
\]
\end{thm}

\begin{proof}
By definition of the transition semigroup,
\[
  \rho_0(a)\,[e^{TQ}]_{ab}
  = \bP_{\rho_0}(X_0=a,\,X_T=b)
  = \bE_{\rho_0}[\delta_b(X_T)\,\delta_a(X_0)].
\]
Applying Theorem~\ref{thm:intertwine} with $n=1$, $s_1=T$, $f_0=\delta_a$, $f_1=\delta_b$ gives
\[
  \bE_{\rho_0}[\delta_b(X_T)\,\delta_a(X_0)]
  =
  \langle M_{\delta_b}P_T M_{\delta_a}\rho_0,\,\one\rangle_{\ell^2(\Gamma)}
  =
  \langle \sigma(\delta_b)\,U_T\,\sigma(\delta_a)\,V\rho_0,\,
  V\one\rangle_{L^2(\Omega)},
\]
where the second equality is the operator identity \eqref{eq:intertwine} together with
$\langle V^*\,\cdot\,,\one\rangle_{\ell^2}=\langle\,\cdot\,,V\one\rangle_{L^2}$.
\end{proof}

\begin{rem}
\begin{enumerate}
\item In the unconditioned-start setting, the initial distribution $\rho_0$ enters the likelihood
explicitly and cannot be discarded. When $\rho_0=\rho_Q$ is stationary, its implicit dependence on $Q$
introduces additional nonlinearity, requiring separate sensitivity or perturbation analysis.

\item The path-space evaluation framework provides a unified operator-theoretic representation of
full-path and endpoint-only likelihoods. This formulation exposes structural parallels between the two
regimes and enables the use of semigroup, spectral, and variational tools.

\item Endpoint-only likelihoods naturally arise in applications where intermediate observations are
unavailable, such as biological population dynamics, chemical reaction networks, and large-scale network
systems with coarse temporal sampling.
\end{enumerate}
\end{rem}

The decomposition of the stationary-start contribution into a Shannon entropy term
\cite{shannon1948mathematical} and a Kullback--Leibler (KL) divergence
\cite{kullback1951information} provides a natural statistical and
information-theoretic interpretation of the log-likelihood.

\begin{thm}[Stationary contribution as a negative relative entropy]
\label{thm-entropy}
Let $\hat{\rho}_0(i)=n_i/N$ denote the empirical distribution of observed start states, and let
$\rho_Q$ denote the unique stationary distribution of an irreducible generator $Q$. Then
\[
S(Q)=\sum_{i\in\Gamma}n_i\log\rho_Q(i)
=
N\sum_{i\in\Gamma}\hat{\rho}_0(i)\log\rho_Q(i)
=
-ND_{\mathrm{KL}}(\hat{\rho}_0\Vert\rho_Q)-NH(\hat{\rho}_0),
\]
where
\[
D_{\mathrm{KL}}(\hat{\rho}_0\Vert\rho_Q)
=
\sum_i\hat{\rho}_0(i)\log\frac{\hat{\rho}_0(i)}{\rho_Q(i)}
\qquad \text{and}\qquad
H(\hat{\rho}_0)=-\sum_i\hat{\rho}_0(i)\log\hat{\rho}_0(i).
\]
Consequently
\[
S(Q)\le -NH(\hat{\rho}_0),
\]
with equality if and only if $\rho_Q=\hat{\rho}_0$. If $\hat{\rho}_0$ has full support, this upper
bound is attained by an irreducible generator. If $\hat{\rho}_0$ has a zero coordinate, the upper
bound is the supremum over irreducible generators and is not attained.
\end{thm}

\begin{proof}
By definition,
\[
S(Q)=N\sum_{i\in\Gamma}\hat{\rho}_0(i)\log\rho_Q(i).
\]
Adding and subtracting
$N\sum_i\hat{\rho}_0(i)\log\hat{\rho}_0(i)$ gives
\[
S(Q)
=
-N\sum_i\hat{\rho}_0(i)\log\frac{\hat{\rho}_0(i)}{\rho_Q(i)}
-NH(\hat{\rho}_0),
\]
which is the stated decomposition. Gibbs' inequality gives
$D_{\mathrm{KL}}(\hat{\rho}_0\Vert\rho_Q)\ge0$, with equality exactly when
$\rho_Q=\hat{\rho}_0$.

If $\hat{\rho}_0$ has full support, the matrix
$
Q_{\hat\rho}=\one\hat{\rho}_0^{\top}-I
$
is an irreducible generator and
$\hat{\rho}_0^{\top}Q_{\hat\rho}=0$, so equality is attained. If
$\hat{\rho}_0$ has a zero coordinate, no stationary distribution of an irreducible finite-state
generator can equal $\hat{\rho}_0$. For
$\rho_\varepsilon=(1-\varepsilon)\hat{\rho}_0+\varepsilon\one/\abs{\Gamma}$,
the generator $\one\rho_\varepsilon^\top-I$ is irreducible and
$\rho_\varepsilon\to\hat{\rho}_0$. Hence
$S(Q_{\rho_\varepsilon})\to-NH(\hat{\rho}_0)$, so the same value is the unattained supremum.
\end{proof}

Thus the stationary contribution is largest when the empirical start distribution can be
realized as the stationary distribution, and otherwise approaches the same entropy bound along
strictly positive stationary laws.

We now consider the semigroup term in the endpoint log-likelihood on the cone of finite-state CTMC
generators. The likelihood is always bounded above. For a common empirical endpoint law at a common
observation horizon, the upper bound is approached by generators with diverging rates and is not
attained.

\begin{thm}[Endpoint-only nonattainment]
\label{thm-teleport}
Let $\Gamma$ be a finite state space and let $\cG(\Gamma)$ denote the set of CTMC generators on
$\Gamma$ with finite rates. Given endpoint-only observations
$\{(a_n,b_n,\tau_n)\}_{n=1}^N$ with $\tau_n>0$, define
$\ell_{\mathrm{end}}(Q)=-\infty$ if any observed transition probability vanishes. Then
$\ell_{\mathrm{end}}$ has a finite supremum over $\cG(\Gamma)$, with the convention
$0\log0=0$ in empirical entropy terms.

Assume in addition that all observations are taken at a common horizon $\bar\tau$, that at least two
distinct start states occur, and that every observed start state has the same empirical endpoint
distribution $\widehat p$. Then
\[
\sup_{Q\in\cG(\Gamma)}\ell_{\mathrm{end}}(Q)
=
N\sum_{j\in\Gamma}\widehat p(j)\log\widehat p(j),
\]
and the supremum is not attained.
\end{thm}

\begin{proof}
For each pair $(i,\tau)$ appearing in the data, define
\[
N(i,\tau)
=
\big|\{n\mid a_n=i,\ \tau_n=\tau\}\big|,
\qquad
\widehat p_{i,\tau}(j)
=
\frac{1}{N(i,\tau)}
\sum_{\substack{n\mid a_n=i\\ \tau_n=\tau}}
\one_{\{b_n=j\}} .
\]
Let
$
\cO=\{(i,\tau)\mid N(i,\tau)>0\},
\qquad
p^Q_{i,\tau}(j)=[e^{\tau Q}]_{ij}.
$,then we have
\[
\ell_{\mathrm{end}}(Q)
=
\sum_{(i,\tau)\in\cO}
N(i,\tau)\sum_{j\in\Gamma}
\widehat p_{i,\tau}(j)\log p^Q_{i,\tau}(j).
\]
Gibbs' inequality gives
\[
\sum_j\widehat p_{i,\tau}(j)\log p^Q_{i,\tau}(j)
\le
\sum_j\widehat p_{i,\tau}(j)\log\widehat p_{i,\tau}(j).
\]
Hence
\[
\ell_{\mathrm{end}}(Q)
\le
\sum_{(i,\tau)\in\cO}
N(i,\tau)\sum_j
\widehat p_{i,\tau}(j)\log\widehat p_{i,\tau}(j)
<\infty.
\]
If $u$ is the uniform distribution on $\Gamma$, then
$Q_0=\one u^\top-I$ is an irreducible generator and $e^{\tau Q_0}$ has strictly positive entries
for every $\tau>0$. Thus $\ell_{\mathrm{end}}(Q_0)>-\infty$, and the supremum is finite. Under the additional assumptions, we define
\[
Q_r=r(\one\widehat p^{\top}-I),\qquad r>0.
\]
This is a CTMC generator and
$
e^{\bar\tau Q_r}
=
e^{-r\bar\tau}I+
\bigl(1-e^{-r\bar\tau}\bigr)\one\widehat p^\top.
$
 Thus every row of $e^{\bar\tau Q_r}$ converges to $\widehat p$ as $r\to\infty$. It follows that
\[
\ell_{\mathrm{end}}(Q_r)
\longrightarrow
N\sum_j\widehat p(j)\log\widehat p(j),
\]
so the Gibbs upper bound is the supremum.

If a finite generator $Q^\star$ attained this value, equality would hold in every Gibbs term.
Therefore every observed start state $i$ would satisfy
$
[e^{\bar\tau Q^\star}]_{i\cdot}=\widehat p.
$
At least two rows of $e^{\bar\tau Q^\star}$ would then be identical. This is impossible because a
matrix exponential is invertible. Hence the supremum is not attained.
\end{proof}

Theorem~\ref{thm-teleport} gives a concrete endpoint-only configuration in which the MLE fails to
exist and a maximizing sequence has diverging rates. This motivates rate control or regularization
for endpoint inference.

\subsection{Regularization}
\label{subsec-reg}
As shown earlier, the maximum likelihood estimator for the infinitesimal generator may fail to
exist without rate control. We therefore introduce regularization and study the size of $Q$ along
directed paths connecting an initial state to a terminal state. The following example uses the
Hilbert--Schmidt norm and the classical sufficient-statistic estimator \cite{albert1962}.

To describe a simple path for a continuous-time chain, let
$0=T_0<T_1<T_2<\cdots$ denote its jump times and let $Z_m=X(T_m)$ be the embedded jump chain.
A path is non-revisiting when the states $Z_m$ encountered before termination are distinct. The
holding of $X$ on each interval $[T_m,T_{m+1})$ is part of the continuous-time trajectory and is
not a revisit. Recall that the Markov property gives
\[
\bP\bigl(X_{t+h}=j\mid X_t=i,\ X_s,\ s<t\bigr)
=
\bP\bigl(X_{t+h}=j\mid X_t=i\bigr).
\]
This property does not itself exclude repeated states in the embedded jump chain. The
non-revisiting condition is therefore a separate modeling assumption on the sequence $\{Z_m\}$.

\begin{ex}[Uniform generator under minimal Hilbert--Schmidt norm]
Let $\{X(t)\}_{t\ge0}$ be a continuous-time Markov process on
$S=\{1,\dots,n\}\cup\{\partial\}$, where $\partial$ is absorbing. Suppose a fully observed
realization follows
\[
1\longrightarrow2\longrightarrow\cdots\longrightarrow n\longrightarrow\partial
\]
without revisiting a transient state, and let $T$ be its realized absorption time. Each transient
state is exited exactly once, so
\[
N_T(i,i+1)=1\quad (1\le i<n),
\qquad
N_T(n,\partial)=1.
\]
Writing $j(i)=i+1$ for $i<n$ and $j(n)=\partial$, the classical estimator
\cite{albert1962} gives
\[
q_{i,j(i)}=\frac1{A_T(i)},
\qquad
q_{ii}=-\frac1{A_T(i)},
\qquad 1\le i\le n,
\]
where the transient-state sojourn times satisfy
$
\sum_{i=1}^nA_T(i)=T.
$ The absorbing row is zero. Hence
\[
\norm{Q}_{\HS}^2
=
\sum_{i=1}^n\bigl(q_{i,j(i)}^2+q_{ii}^2\bigr)
=
2\sum_{i=1}^nA_T(i)^{-2}.
\]
Since $x\mapsto x^{-2}$ is convex on $(0,\infty)$, Jensen's inequality gives
\[
\frac1n\sum_{i=1}^nA_T(i)^{-2}
\ge
\left(\frac1n\sum_{i=1}^nA_T(i)\right)^{-2}
=
\left(\frac Tn\right)^{-2}.
\]
Equality holds exactly when all $A_T(i)$ agree. The minimizer is therefore
$A_T(i)=T/n$ for every transient state and the corresponding nonzero transition rates are
$q_{i,j(i)}=n/T$.
\end{ex}

The example motivates explicit norm control when the timing information is not observed. In the
endpoint problem below, this control is supplied by the frame regularizer.

Beyond existence considerations, the generator admits a spectral characterization through the
Euclidean operator $QQ^\top$.

\begin{thm}[Riesz projection for $QQ^\top$]\label{thm-RieszQQt}
Let $Q$ be an irreducible finite-state generator and let $\rho_Q$ denote its stationary distribution
as a column vector. Let $\Gamma_0$ be a positively oriented simple closed contour enclosing $0$ and
no other point of $\sigma(QQ^\top)$. Then
\[
\Pi_0
=
\frac{1}{2\pi i}
\oint_{\Gamma_0}(zI-QQ^\top)^{-1}\,dz
\]
is the Euclidean orthogonal projection onto $\operatorname{span}\{\rho_Q\}$ and
\[
\Pi_0
=
\frac{\rho_Q\rho_Q^\top}{\rho_Q^\top\rho_Q}.
\]
\end{thm}

\begin{proof}
The matrix $QQ^\top$ is symmetric and
\[
x^\top QQ^\top x=\norm{Q^\top x}_2^2\ge0.
\]
Moreover,
$
\ker(QQ^\top)=\ker(Q^\top).
$.For an irreducible generator, the stationary distribution is unique and satisfies
$Q^\top\rho_Q=0$, so
$
\ker(Q^\top)=\operatorname{span}\{\rho_Q\}
$
\cite{norris1997,Anderson1991}. Therefore $0$ is a simple eigenvalue of $QQ^\top$. Standard
finite-dimensional spectral theory gives
\[
\frac{1}{2\pi i}
\oint_{\Gamma_0}(zI-QQ^\top)^{-1}\,dz
\]
as the spectral projection onto $\ker(QQ^\top)$
\cite{Kato1995}. Since $QQ^\top$ is symmetric, this projection is Euclidean
orthogonal, and the displayed rank-one formula follows.
\end{proof}

The spectral description gives continuity of the stationary distribution under perturbations. The
eigenvalue $0$ of $QQ^\top$ is simple and isolated for every irreducible generator, so standard
finite-dimensional perturbation theory gives continuous dependence of the associated Riesz
projection on $Q$ \cite[Chapter~6]{HornJohnson2013}, \cite[Chapters~4 and 5]{stewart1990matrix}. In particular, if
$Q_k\to Q$ through generators and $Q$ is irreducible, then $Q_k$ is irreducible for all sufficiently
large $k$ and
\[
\Pi_0(Q_k)\longrightarrow\Pi_0(Q).
\]
Since $\Pi_0(Q)$ projects onto $\operatorname{span}\{\rho_Q\}$ and
$\one^\top\rho_Q=1$, it follows that $Q\mapsto\rho_Q$ is continuous on the irreducible part of the
generator cone.

Irreducibility is relatively open in the cone of generators. Indeed, it is equivalent to strong
connectivity of the directed graph with edges $i\to j$ whenever $q_{ij}>0$. A finite collection of
strictly positive rates witnessing strong connectivity remains positive under sufficiently small
perturbations within the generator cone. The matrix exponential is real analytic in $Q$
\cite{Higham2008}, so $Q\mapsto e^{tQ}$ is continuous for every fixed $t\ge0$.

These continuity properties will be used only when the stationary distribution is part of the
likelihood.

\begin{thm}[Existence of a regularized maximizer for endpoint data]\label{thm-reg-exist}
Let
\[
\ell_{\mathrm{end}}(Q)
=
\sum_{n=1}^N\log[e^{T_nQ}]_{a_nb_n}
\]
be the semigroup part of the endpoint log-likelihood for a fixed initial law independent of $Q$.
Let
$
\cG
=
\Bigl\{Q\mid q_{ij}\ge0\text{ for }i\neq j,\ \sum_jq_{ij}=0\text{ for every }i\Bigr\}.
$
Fix a matrix norm $\norm{\cdot}_{1,1}$ and $R>0$, and let
$
\cG_R=\{Q\in\cG\mid\norm{Q}_{1,1}\le R\}.
$
If $\Phi$ is a lower semicontinuous map from $\cG_R$ to $[0,\infty)$ and $\gamma>0$, define
\[
J_\gamma(Q)=\ell_{\mathrm{end}}(Q)-\gamma\Phi(Q).
\]
Then there exists $Q_\gamma^\star\in\cG_R$ such that $
J_\gamma(Q_\gamma^\star)=\sup_{Q\in\cG_R}J_\gamma(Q).
$
\end{thm}

\begin{proof}
Identify the real $d\times d$ matrices with $\bR^{d^2}$. The generator cone $\cG$ is closed, and the
norm ball $\{Q\mid\norm{Q}_{1,1}\le R\}$ is compact in finite dimension. Hence $\cG_R$ is compact.

For fixed $t\ge0$ and states $a,b$, the map
\[
Q\longmapsto[e^{tQ}]_{ab}
\]
is continuous because the matrix exponential is analytic in $Q$ \cite{Higham2008}. The extended
logarithm is upper semicontinuous on $[0,\infty)$, so $\ell_{\mathrm{end}}$ is upper
semicontinuous. Since $\Phi$ is lower semicontinuous, $-\gamma\Phi$ is upper semicontinuous.
Therefore $J_\gamma$ is upper semicontinuous on the compact set $\cG_R$, and the supremum is
attained \cite{RockafellarWets1998}.
\end{proof}

The theorem gives existence for a penalized problem on a prescribed norm ball. Section~\ref{sec-existence}
uses a different formulation, in which $R_Q$ is minimized on a likelihood superlevel set. The two
formulations are not identified with each other. Their existence arguments use different compactness
mechanisms.

If a stationary-start term is included and the generator is restricted locally to the irreducible
region, the continuity of $\rho_Q$ established above applies to that additional term.

\section{Characterization of a constrained optimization problem and existence of a minimizer}
\label{sec-existence}
Sections~\ref{sec:suff} and~\ref{sec-endpoint} represented the law of the Markov chain
through the path-space evaluation and Koopman framework. Theorem~\ref{thm-teleport} gives an
endpoint data configuration for which the likelihood has a maximizing sequence with diverging
rates and no finite maximizer, so rate control is needed for a uniformly well-posed estimator. The induced $(1,1)$ operator norm is a natural quantity to control. We use a graph-adapted
coefficient functional that gives an explicit upper bound for this norm. We decompose the
generator in a Parseval frame\cite{christensen2016frames} built from the incidence Dirac operator, read off the frame
coefficients as traces, bound the induced $(1,1)$ norm by a weighted $\ell^1$ functional of
those coefficients, and use that functional in the regularized estimation problem.

Throughout, $\Gamma=V\cup E$ is connected, $D$ is the real symmetric
incidence Dirac operator on $\ell^2(\Gamma)$, and
$Du_\mu=\lambda_\mu u_\mu$, where $u_1,\ldots,u_n$ is a real
orthonormal eigenbasis of $D$ \cite{Parlett1998}, with $n=|\Gamma|$. Let $\val(\Gamma)(\alpha)$ denote the incidence degree of
$\alpha\in\Gamma$ and set $a=\norm{\val(\Gamma)}_\infty$.

\subsection{The Dirac-operator based frame representation}
For each eigenfunction $u_\mu$ let $M_\mu=\diag(u_\mu)$ be the corresponding multiplication
operator, and define the Dirac frame elements
\[
   G_{\mu\nu}=M_\nu\,\cD\,M_\mu,
   \qquad\text{so that}\qquad
   (G_{\mu\nu})_{\alpha\beta}=u_\nu(\alpha)\,\cD_{\alpha\beta}\,u_\mu(\beta).
\]
Because $\cD_{\alpha\alpha}=0$, each $G_{\mu\nu}$ has zero diagonal and support inside the
incidence support of $\cD$. Write
$
   S=\{(\alpha,\beta)\mid\cD_{\alpha\beta}\neq0\}
$
for that support, and let
\[
   \cS=\bigl\{A\in\bR^{n\times n}\mid A_{\alpha\beta}=0\text{ for }(\alpha,\beta)\notin S\bigr\}.
\]
Let $\mathcal{A}=\bigl\{\diag(g)\mid g\in\bR^{\Gamma}\bigr\}$, then $\cS$ is the off-diagonal graph-supported operator space and $\mathcal{A}$ is the
algebra of diagonal operators. Since $\cD_{\alpha\alpha}=0$, every element of $\cS$ has zero
diagonal, so $\cS\cap\mathcal{A}=\{0\}$, and we set
\[
   \mathcal{M}=\cS\oplus\mathcal{A},
   \qquad \dim\mathcal{M}=\abs S+n .
\]
The space $\mathcal{M}$ consists of exactly those operators whose off-diagonal entries respect
the incidence relations of the graph, and it contains every graph-supported generator. All
operator spaces carry the Hilbert--Schmidt inner product
$\ip{A}{B}=\Tr(A^{\top}B)=\sum_{\alpha,\beta}A_{\alpha\beta}B_{\alpha\beta}$, with associated
norm $\norm{\cdot}_{\mathrm{HS}}$.

Since $\Gamma=(V,E)$ is a finite simple graph, the incidence matrix $B$ has entries in $\{0,\pm1\}$,
and therefore
\begin{equation}\label{eq-unimodular}
   \abs{\cD_{\alpha\beta}}=1\qquad\text{for every }(\alpha,\beta)\in S .
\end{equation}
This normalization is used in the reconstruction below.

\begin{lemma}[The Dirac frame elements form a Parseval frame for $\cS$]\label{lem-frame}
Assume \eqref{eq-unimodular}. Then for every $A\in\cS$,
\[
   \sum_{\mu,\nu=1}^{n}\ip{A}{G_{\mu\nu}}\,G_{\mu\nu}=A ,
   \qquad
   \sum_{\mu,\nu=1}^{n}\bigl\lvert\ip{A}{G_{\mu\nu}}\bigr\rvert^{2}=\norm{A}_{\mathrm{HS}}^{2}.
\]
Thus $\{G_{\mu\nu}\}_{\mu,\nu=1}^{n}$ is a Parseval frame for $\cS$, tight with frame constant
$1$ and spanning $\cS$. It is overcomplete whenever $n^{2}>\abs S$, and the canonical dual
frame coincides with the frame itself.
\end{lemma}

\begin{proof}
Fix $A\in\cS$ and compute the $(\gamma,\delta)$ entry of the frame operator applied to $A$. By
the definition of $G_{\mu\nu}$,
\[
   \ip{A}{G_{\mu\nu}}=\sum_{\alpha,\beta}A_{\alpha\beta}\,u_\nu(\alpha)\,\cD_{\alpha\beta}\,u_\mu(\beta),
\]
so that
\[
   \Bigl(\sum_{\mu,\nu}\ip{A}{G_{\mu\nu}}G_{\mu\nu}\Bigr)_{\gamma\delta}
   =\sum_{\mu,\nu}\Bigl(\sum_{\alpha,\beta}A_{\alpha\beta}u_\nu(\alpha)\cD_{\alpha\beta}u_\mu(\beta)\Bigr)
     u_\nu(\gamma)\,\cD_{\gamma\delta}\,u_\mu(\delta).
\]
The sums over $\mu$ and over $\nu$ separate, so the right-hand side equals
\[
   \cD_{\gamma\delta}\sum_{\alpha,\beta}A_{\alpha\beta}\,\cD_{\alpha\beta}
   \Bigl(\sum_{\nu}u_\nu(\alpha)u_\nu(\gamma)\Bigr)
   \Bigl(\sum_{\mu}u_\mu(\beta)u_\mu(\delta)\Bigr).
\]
Let $U=(u_\mu(\alpha))_{\alpha\mu}$. Orthonormality of $\{u_\mu\}$ means $U^{\top}U=I$, hence
also $UU^{\top}=I$, and the two inner sums are entries of $UU^{\top}$, equal to
$\delta_{\alpha\gamma}$ and $\delta_{\beta\delta}$. Only the term with $\alpha=\gamma$ and
$\beta=\delta$ survives, giving
\[
   \Bigl(\sum_{\mu,\nu}\ip{A}{G_{\mu\nu}}G_{\mu\nu}\Bigr)_{\gamma\delta}
   =\cD_{\gamma\delta}^{2}\,A_{\gamma\delta}.
\]
The frame operator is therefore entrywise multiplication by $\cD_{\alpha\beta}^{2}$. If
$(\gamma,\delta)\notin S$ then $A_{\gamma\delta}=0$ because $A\in\cS$, and both sides vanish.
If $(\gamma,\delta)\in S$ then $\cD_{\gamma\delta}^{2}=1$ by \eqref{eq-unimodular}, and the
entry equals $A_{\gamma\delta}$. Hence the frame operator is the identity on $\cS$, which is
the reconstruction identity. Pairing that identity with $A$ gives
\[
   \norm{A}_{\mathrm{HS}}^{2}=\ip{A}{A}
   =\Bigl\langle\sum_{\mu,\nu}\ip{A}{G_{\mu\nu}}G_{\mu\nu},A\Bigr\rangle
   =\sum_{\mu,\nu}\bigl\lvert\ip{A}{G_{\mu\nu}}\bigr\rvert^{2},
\]
which is the Parseval identity. In particular every $A\in\cS$ is a linear combination of the
$G_{\mu\nu}$, so they span $\cS$, and a Parseval frame is its own canonical dual because its
frame operator is the identity.

Only the orthonormality of $\{u_\mu\}$ entered the computation, and not the eigenvalue relation
$\cD u_\mu=\lambda_\mu u_\mu$. The conclusion is therefore independent of the choice of
orthonormal basis within an eigenspace of $\cD$, which is relevant here because $\cD$ has a
harmonic kernel and a spectrum symmetric about the origin, so its eigenvalues are typically
degenerate.
\end{proof}

\begin{lemma}[Orthonormality of the diagonal multipliers]\label{lem-diagbasis}
The family $\{M_\lambda\}_{\lambda=1}^{n}$ is an orthonormal basis of $\mathcal{A}$, and
$\ip{G_{\mu\nu}}{M_\lambda}=0$ for all $\mu,\nu,\lambda$. Consequently $\cS$ and $\mathcal{A}$
are orthogonal in the Hilbert--Schmidt inner product.
\end{lemma}

\begin{proof}
Since $M_\lambda=\diag(u_\lambda)$ is diagonal,
$\ip{M_\lambda}{M_{\lambda'}}=\sum_{\alpha}u_\lambda(\alpha)u_{\lambda'}(\alpha)=\delta_{\lambda\lambda'}$
by orthonormality of $\{u_\lambda\}$, so the family is orthonormal. It has $n$ elements and
$\dim\mathcal{A}=n$, so it is a basis of $\mathcal{A}$. For the second claim, the
Hilbert--Schmidt pairing of a diagonal operator with any operator sees only diagonal entries,
and $(G_{\mu\nu})_{\alpha\alpha}=u_\nu(\alpha)\cD_{\alpha\alpha}u_\mu(\alpha)=0$ because
$\cD_{\alpha\alpha}=0$. Hence $\ip{G_{\mu\nu}}{M_\lambda}=\sum_\alpha(G_{\mu\nu})_{\alpha\alpha}u_\lambda(\alpha)=0$.
Since the $G_{\mu\nu}$ span $\cS$ by Lemma~\ref{lem-frame} and the $M_\lambda$ span
$\mathcal{A}$, the two subspaces are orthogonal.
\end{proof}

\begin{proposition}[Parseval frame on graph-supported operators]\label{prop-fullframe}
Assume \eqref{eq-unimodular}. Then
$\{G_{\mu\nu}\}_{\mu,\nu=1}^{n}\cup\{M_\lambda\}_{\lambda=1}^{n}$ is a Parseval frame for
$\mathcal{M}=\cS\oplus\mathcal{A}$. Every $Q\in\mathcal{M}$ satisfies
\begin{equation}\label{eq-reconstruct}
   Q=\sum_{\mu,\nu=1}^{n}c_{\mu\nu}\,G_{\mu\nu}+\sum_{\lambda=1}^{n}d_\lambda\,M_\lambda,
   \qquad
   c_{\mu\nu}=\ip{Q}{G_{\mu\nu}},\quad d_\lambda=\ip{Q}{M_\lambda},
\end{equation}
together with the Parseval identity
\begin{equation}\label{eq-parseval}
   \sum_{\mu,\nu}\abs{c_{\mu\nu}}^{2}+\sum_{\lambda}\abs{d_\lambda}^{2}=\norm{Q}_{\mathrm{HS}}^{2}.
\end{equation}
In particular the representation \eqref{eq-reconstruct} recovers both the off-diagonal and the
diagonal part of $Q$, and the coefficient map $Q\mapsto(c,d)$ is injective on $\mathcal{M}$.
\end{proposition}

\begin{proof}
Write $Q=Q_{\mathrm{off}}+Q_{\mathrm{diag}}$ with $Q_{\mathrm{off}}\in\cS$ and
$Q_{\mathrm{diag}}\in\mathcal{A}$, this decomposition exists and is unique because
$\mathcal{M}=\cS\oplus\mathcal{A}$, and it is orthogonal by Lemma~\ref{lem-diagbasis}. By that
same lemma, $\ip{Q}{G_{\mu\nu}}=\ip{Q_{\mathrm{off}}}{G_{\mu\nu}}$, since the diagonal part is
orthogonal to every $G_{\mu\nu}$, and $\ip{Q}{M_\lambda}=\ip{Q_{\mathrm{diag}}}{M_\lambda}$,
since every element of $\cS$ has zero diagonal and is therefore orthogonal to every
$M_\lambda$. Applying Lemma~\ref{lem-frame} to $A=Q_{\mathrm{off}}\in\cS$ gives
\[
   \sum_{\mu,\nu}c_{\mu\nu}G_{\mu\nu}
   =\sum_{\mu,\nu}\ip{Q_{\mathrm{off}}}{G_{\mu\nu}}G_{\mu\nu}=Q_{\mathrm{off}},
\]
and expanding $Q_{\mathrm{diag}}$ in the orthonormal basis of Lemma~\ref{lem-diagbasis} gives
\[
   \sum_{\lambda}d_\lambda M_\lambda
   =\sum_{\lambda}\ip{Q_{\mathrm{diag}}}{M_\lambda}M_\lambda=Q_{\mathrm{diag}} .
\]
Adding the two identities yields \eqref{eq-reconstruct}. For \eqref{eq-parseval}, the Parseval
identity of Lemma~\ref{lem-frame} gives $\sum_{\mu,\nu}\abs{c_{\mu\nu}}^{2}=\norm{Q_{\mathrm{off}}}_{\mathrm{HS}}^{2}$,
orthonormality gives $\sum_{\lambda}\abs{d_\lambda}^{2}=\norm{Q_{\mathrm{diag}}}_{\mathrm{HS}}^{2}$,
and orthogonality of the two components gives
$\norm{Q}_{\mathrm{HS}}^{2}=\norm{Q_{\mathrm{off}}}_{\mathrm{HS}}^{2}+\norm{Q_{\mathrm{diag}}}_{\mathrm{HS}}^{2}$.
Since the union of the two families reproduces every $Q\in\mathcal{M}$ and satisfies the
Parseval identity, it is a Parseval frame for $\mathcal{M}$. Injectivity of $Q\mapsto(c,d)$ is
immediate from \eqref{eq-reconstruct}, or from \eqref{eq-parseval}, since $(c,d)=0$ forces
$\norm{Q}_{\mathrm{HS}}=0$.
\end{proof}

\begin{lemma}[Frame coefficients as traces]\label{lem-trace}
For every $Q\in\mathcal{M}$ and all $\mu,\nu,\lambda$,
\[
   c_{\mu\nu}=\ip{Q}{G_{\mu\nu}}=\Tr\bigl(M_\nu\,Q\,M_\mu\,\cD\bigr),
   \qquad
   d_\lambda=\ip{Q}{M_\lambda}=\Tr\bigl(M_\lambda\,Q\bigr).
\]
\end{lemma}

\begin{proof}
Since $M_\nu$ and $M_\mu$ are diagonal, the $(\alpha,\alpha)$ entry of $M_\nu QM_\mu\cD$ is
\[
   \bigl(M_\nu QM_\mu\cD\bigr)_{\alpha\alpha}
   =\sum_{\beta}u_\nu(\alpha)\,Q_{\alpha\beta}\,u_\mu(\beta)\,\cD_{\beta\alpha},
\]
and summing over $\alpha$ gives
$
   \Tr\bigl(M_\nu QM_\mu\cD\bigr)
   =\sum_{\alpha,\beta}Q_{\alpha\beta}\,u_\nu(\alpha)\,u_\mu(\beta)\,\cD_{\beta\alpha}.
$
The operator $\cD$ is symmetric, so $\cD_{\beta\alpha}=\cD_{\alpha\beta}$, and the right-hand
side equals $\sum_{\alpha,\beta}Q_{\alpha\beta}(G_{\mu\nu})_{\alpha\beta}=\ip{Q}{G_{\mu\nu}}$.
For the second identity, $M_\lambda$ is diagonal, so
$$\Tr(M_\lambda Q)=\sum_{\alpha}u_\lambda(\alpha)Q_{\alpha\alpha}
=\sum_{\alpha,\beta}Q_{\alpha\beta}(M_\lambda)_{\alpha\beta}=\ip{Q}{M_\lambda}$$ Hence proved.
\end{proof}

\begin{remark}[Order of the multipliers]
The two multipliers in Lemma~\ref{lem-trace} do not commute past $Q$. The same computation
gives
$\Tr(M_\mu QM_\nu\cD)=\sum_{\alpha,\beta}Q_{\alpha\beta}u_\mu(\alpha)u_\nu(\beta)\cD_{\alpha\beta}
=\ip{Q}{G_{\nu\mu}}=c_{\nu\mu}$, so exchanging $M_\mu$ and $M_\nu$ transposes the coefficient
array. Since a generator is not symmetric in general, $c_{\mu\nu}\neq c_{\nu\mu}$, and the order
displayed in Lemma~\ref{lem-trace} is the one that reproduces \eqref{eq-reconstruct}. If a
complex orthonormal eigenbasis is used, the coefficients are
$c_{\mu\nu}=\ip{Q}{G_{\mu\nu}}=\Tr(G_{\mu\nu}^{*}Q)$ and the multipliers are conjugated
accordingly.
\end{remark}

\subsection{A H\"older bound for the frame elements}
Recall that $\norm{A}_{1,1}=\max_\beta\sum_\alpha\abs{A_{\alpha\beta}}$ and
$\norm{A}_{\infty,\infty}=\max_\alpha\sum_\beta\abs{A_{\alpha\beta}}$, that
$\norm{M_g}_{p,p}=\norm{g}_\infty$ for $p\in\{1,\infty\}$, and that, since $\cD$ is symmetric,
$\norm{\cD}_{1,1}=\norm{\cD}_{\infty,\infty}=\norm{\val(\Gamma)}_\infty=a$.

\begin{lemma}[H\"older bound for a Dirac sandwich]\label{lem-holder}
For $g,h\in\ell^\infty(\Gamma)$ and $p\in\{1,\infty\}$,
\[
   \norm{M_g\,\cD\,M_h}_{p,p}\le\norm{g}_\infty\norm{\cD}_{p,p}\norm{h}_\infty .
\]
Consequently, for all $\mu,\nu,\lambda$ and $p\in\{1,\infty\}$,
\[
   \norm{G_{\mu\nu}}_{p,p}\le a\,\norm{u_\mu}_\infty\norm{u_\nu}_\infty,
   \qquad
   \norm{M_\lambda}_{p,p}=\norm{u_\lambda}_\infty .
\]
\end{lemma}

\begin{proof}
Induced operator norms are submultiplicative, so
$\norm{M_g\cD M_h}_{p,p}\le\norm{M_g}_{p,p}\norm{\cD}_{p,p}\norm{M_h}_{p,p}$, and
$\norm{M_g}_{p,p}=\norm{g}_\infty$ for $p\in\{1,\infty\}$ gives the first inequality. Taking
$g=u_\nu$ and $h=u_\mu$, and using $\norm{\cD}_{p,p}=a$ for $p\in\{1,\infty\}$, gives the bound
on $\norm{G_{\mu\nu}}_{p,p}$. The identity for $\norm{M_\lambda}_{p,p}$ is the same statement
about multiplication operators applied to $g=u_\lambda$.
\end{proof}

\begin{remark}\label{rem-weights}
Since $\norm{u_\mu}_2=1$, the elementary inequalities
$n^{-1/2}\norm{u_\mu}_2\le\norm{u_\mu}_\infty\le\norm{u_\mu}_2$ give
$n^{-1/2}\le\norm{u_\mu}_\infty\le1$. Thus the factors $\norm{u_\mu}_\infty$ in the
bounds of Lemma~\ref{lem-holder} are uniformly bounded away from zero and at most $1$.
\end{remark}

\subsection{The frame regularizer and a bound for the generator norm}
Proposition~\ref{prop-fullframe} and Lemma~\ref{lem-holder} combine into a computable upper
bound for the induced $(1,1)$ norm of a generator.

\begin{definition}[Frame regularizer]\label{def-RQ}
For $Q\in\mathcal{M}$ with frame coefficients $c_{\mu\nu}=\Tr(M_\nu QM_\mu\cD)$ and
$d_\lambda=\Tr(M_\lambda Q)$ as in Lemma~\ref{lem-trace}, set
\[
   R_Q=a\sum_{\mu,\nu=1}^{n}\abs{c_{\mu\nu}}\,\norm{u_\mu}_\infty\norm{u_\nu}_\infty
        +\sum_{\lambda=1}^{n}\abs{d_\lambda}\,\norm{u_\lambda}_\infty .
\]
\end{definition}

\begin{thm}[Upper bound for the generator norm]\label{thm-upper}
For every $Q\in\mathcal{M}$ and $p\in\{1,\infty\}$,
\[
   \norm{Q}_{p,p}\le R_Q .
\]
In particular $\norm{Q}_{1,1}\le R_Q$ for every graph-supported continuous-time Markov
generator $Q$.
\end{thm}

\begin{proof}
By Proposition~\ref{prop-fullframe},
$Q=\sum_{\mu,\nu}c_{\mu\nu}G_{\mu\nu}+\sum_{\lambda}d_\lambda M_\lambda$, a finite sum. The
induced norm $\norm{\cdot}_{p,p}$ is a norm, so by the triangle inequality and absolute
homogeneity,
\[
   \norm{Q}_{p,p}
   \le\sum_{\mu,\nu}\abs{c_{\mu\nu}}\norm{G_{\mu\nu}}_{p,p}
      +\sum_{\lambda}\abs{d_\lambda}\norm{M_\lambda}_{p,p}.
\]
Inserting the bounds of Lemma~\ref{lem-holder}, namely
$\norm{G_{\mu\nu}}_{p,p}\le a\norm{u_\mu}_\infty\norm{u_\nu}_\infty$ and
$\norm{M_\lambda}_{p,p}=\norm{u_\lambda}_\infty$, gives
\[
   \norm{Q}_{p,p}
   \le a\sum_{\mu,\nu}\abs{c_{\mu\nu}}\norm{u_\mu}_\infty\norm{u_\nu}_\infty
      +\sum_{\lambda}\abs{d_\lambda}\norm{u_\lambda}_\infty
   =R_Q .
\]
The final statement is the case $p=1$, since every graph-supported generator lies in
$\mathcal{M}$.
\end{proof}

\begin{lemma}[$R$ is a norm, with an explicit lower bound]\label{lem-Rnorm}
The map $Q\mapsto R_Q$ is a norm on $\mathcal{M}$. Moreover, with
\[
   \kappa=\min\bigl\{a\,n^{-1},\,n^{-1/2}\bigr\}>0,
\]
one has $R_Q\ge\kappa\norm{Q}_{\mathrm{HS}}$ for every $Q\in\mathcal{M}$. In particular
$Q\mapsto R_Q$ is continuous and coercive on $\mathcal{M}$.
\end{lemma}

\begin{proof}
By Lemma~\ref{lem-trace} each $c_{\mu\nu}$ and each $d_\lambda$ is a linear functional of $Q$,
so $R_Q$ is a finite sum of nonnegative multiples of absolute values of linear functionals.
Hence $R_Q\ge0$, $R_{tQ}=\abs t R_Q$ for $t\in\bR$, and $R_{Q+Q'}\le R_Q+R_{Q'}$, so $R$ is a
seminorm. For definiteness, suppose $R_Q=0$. All the weights are strictly positive by
Remark~\ref{rem-weights} and $a\ge1$, so every $c_{\mu\nu}$ and every $d_\lambda$ vanishes, and
then $Q=0$ by \eqref{eq-reconstruct}. Thus $R$ is a norm.

For the lower bound, Remark~\ref{rem-weights} gives
$\norm{u_\mu}_\infty\norm{u_\nu}_\infty\ge n^{-1/2}\cdot n^{-1/2}=n^{-1}$ and
$\norm{u_\lambda}_\infty\ge n^{-1/2}$, so each weight in Definition~\ref{def-RQ} is at least
$\kappa$, whence
\[
   R_Q\ \ge\ \kappa\Bigl(\sum_{\mu,\nu}\abs{c_{\mu\nu}}+\sum_{\lambda}\abs{d_\lambda}\Bigr).
\]
The $\ell^1$ norm of a finite vector dominates its $\ell^2$ norm, so the bracket is at least
$\bigl(\sum_{\mu,\nu}\abs{c_{\mu\nu}}^{2}+\sum_{\lambda}\abs{d_\lambda}^{2}\bigr)^{1/2}$, which
equals $\norm{Q}_{\mathrm{HS}}$ by the Parseval identity \eqref{eq-parseval}. This gives
$R_Q\ge\kappa\norm{Q}_{\mathrm{HS}}$. Continuity holds because $R$ is a norm on a
finite-dimensional space, and coercivity, meaning $R_Q\to\infty$ as
$\norm{Q}_{\mathrm{HS}}\to\infty$, follows from the same inequality.
\end{proof}

\subsection{Kato's inequality and formulation of the estimation problem}
The reconstruction of $Q$ is a constrained minimization. A direct optimization of
$\norm{Q}_{1,1}$ is inconvenient because the likelihood depends on $Q$ through the matrix
exponential. We therefore minimize the frame regularizer $R_Q$ of Definition~\ref{def-RQ}, which
dominates $\norm{Q}_{1,1}$ by Theorem~\ref{thm-upper} and is explicit in the frame coefficients.
For a real vector $u\in L^2(\Gamma)$ define
\[
(\sgn u)(x)
=
\begin{cases}
u(x)/\abs{u(x)} & u(x)\neq0,\\
0 & u(x)=0.
\end{cases}
\]

\begin{definition}[Kato's inequality {\cite{simon1977,arendt1984kato}}]
A real operator $T$ on $L^2(\Gamma)$ obeys Kato's inequality if, for every real $u$ and every
$f\ge0$,
\[
\ip{M_{\sgn u}f}{Tu}\le\ip{f}{T\abs u}.
\]
\end{definition}

This is the weak, paired form of the abstract Kato inequality introduced by Simon
\cite{simon1977} for generators of positivity preserving semigroups and used by Arendt
\cite{arendt1984kato} in the setting of Banach lattices. On a general Banach lattice this
condition alone does not characterize positivity of the generated semigroup; Arendt's
characterization requires in addition a strictly positive set of subeigenvectors of the adjoint
\cite[Thm.~1.6]{arendt1984kato}. In the finite-dimensional setting considered here that extra
hypothesis is automatic, and the following three-way equivalence holds as stated.

\begin{thm}\label{thm-kato}
For a real operator $T$ on the finite-dimensional space $L^2(\Gamma)$, the following are
equivalent.
\begin{enumerate}[label={\rm(\roman*)}]
\item $T$ obeys Kato's inequality.
\item $T_{ij}\ge0$ for all $i\neq j$.
\item $e^{tT}$ is positivity preserving for all $t\ge0$.
\end{enumerate}
\end{thm}

\begin{proof}
Assume (i). For $i\neq j$, take $u=\delta_j$ and $f=\delta_i$. Then
$M_{\sgn u}f=0$ and Kato's inequality gives
$
0\le\ip{\delta_i}{T\delta_j}=T_{ij},
$, so (ii) holds.

Assume (ii). Choose $c\ge\max_i\abs{T_{ii}}$. Then $B=T+cI$ is entrywise nonnegative, so every
power $B^m$ is entrywise nonnegative. Hence $e^{tB}$ is positivity preserving and
$
e^{tT}=e^{-ct}e^{tB}
$
is positivity preserving for every $t\ge0$. Thus (iii) holds. The equivalence of (ii) and (iii)
is the classical characterization of essentially nonnegative, or Metzler, matrices
\cite{varga2000matrix}; we include the short argument to keep the proof self-contained.

Assume (iii). For $i\neq j$,
$
T_{ij}
=
\lim_{t\downarrow0}\frac{[e^{tT}]_{ij}}{t}\ge0,
$,
so (ii) follows.

Finally assume (ii). It is enough by linearity in $f$ to take $f=\delta_i$. Then
\[
(\sgn u_i)(Tu)_i
=
T_{ii}\abs{u_i}
+
\sum_{j\neq i}T_{ij}(\sgn u_i)u_j
\le
T_{ii}\abs{u_i}
+
\sum_{j\neq i}T_{ij}\abs{u_j}
=
(T\abs u)_i.
\]
Thus (i) holds.
\end{proof}

\subsubsection{The regularized maximum-likelihood problem}
Let $\{(x_k,y_k,t_k)\}_{k=1}^{N}$ be endpoint observations with $x_k,y_k\in\Gamma$ and
$t_k>0$. In this subsection the initial law is fixed independently of $Q$, so its contribution to
the log-likelihood is an additive constant. We therefore write
\[
\ell(Q)
=
\sum_{k=1}^{N}\log\bigl[e^{t_kQ}\bigr]_{x_ky_k}
\in[-\infty,0]
\]
with $\log0=-\infty$. The stationary-start likelihood of
Theorem~\ref{thm-entropy} is a separate model because its initial term depends on $Q$.

Fix a likelihood level $p\in(0,1]$ and define
\[
\mathcal{C}
=
\bigl\{Q\in\mathcal{M}\mid
Q_{\alpha\beta}\ge0\text{ for }\alpha\neq\beta,\ Q\one=0\bigr\},
\qquad
\mathcal{F}
=
\bigl\{Q\in\mathcal{C}\mid\ell(Q)\ge\log p\bigr\}.
\]
The estimator solves
\begin{equation}\label{eq-opt}
\min_{Q\in\mathcal{M}}R_Q
\qquad\text{subject to}\qquad
Q_{\alpha\beta}\ge0\text{ for }\alpha\neq\beta,
\qquad
Q\one=0,
\qquad
\ell(Q)\ge\log p.
\end{equation}
The first two constraints define a continuous-time Markov generator. By
Theorem~\ref{thm-kato}, they make $e^{tQ}$ positivity preserving for every $t\ge0$. The third
constraint retains generators at the prescribed likelihood level. The objective is the weighted
$\ell^1$ functional of the frame coefficients from Definition~\ref{def-RQ}, and
$\norm{Q}_{1,1}\le R_Q$ by Theorem~\ref{thm-upper}.

\begin{lemma}[The semigroup entries are continuous and bounded on $\mathcal{C}$]\label{lem-cont}
For every $t\ge0$ and every $x,y\in\Gamma$, the map $Q\mapsto[e^{tQ}]_{xy}$ is continuous on
$\mathcal{M}$, and for $Q\in\mathcal{C}$ it takes values in $[0,1]$. Consequently
$\ell$ is continuous from $\mathcal{C}$ into the extended interval $[-\infty,0]$, and
$\mathcal{F}$ is a closed subset of $\mathcal{M}$.
\end{lemma}

\begin{proof}
The exponential series $e^{tA}=\sum_{m\ge0}t^mA^m/m!$ converges uniformly on bounded subsets of
the finite-dimensional space $\mathcal{M}$, so $A\mapsto e^{tA}$ is continuous, and composing
with the continuous coordinate functional $B\mapsto B_{xy}$ gives continuity of
$Q\mapsto[e^{tQ}]_{xy}$.

Let $Q\in\mathcal{C}$. By Theorem~\ref{thm-kato}, applied with $T=Q$, the off-diagonal
nonnegativity gives $[e^{tQ}]_{xy}\ge0$ for all $x,y$ and all $t\ge0$. From $Q\one=0$ we get
$Q^m\one=0$ for all $m\ge1$, hence
$e^{tQ}\one=\one+\sum_{m\ge1}t^mQ^m\one/m!=\one$, so each row of $e^{tQ}$ sums to $1$. Combined
with nonnegativity of all entries, this forces $[e^{tQ}]_{xy}\le1$. Therefore
$[e^{tQ}]_{xy}\in[0,1]$.

For the statement about $\ell$, the extended logarithm from $[0,1]$ to $[-\infty,0]$ is continuous
when $[-\infty,0]$ carries its usual order topology, so each summand
$Q\mapsto\log[e^{t_kQ}]_{x_ky_k}$ is continuous on $\mathcal{C}$ with values in $[-\infty,0]$.
A finite sum of such terms is well defined and continuous, since all terms are bounded above by
$0$ and no expression of the form $\infty-\infty$ can occur. Hence $\ell$ is continuous on
$\mathcal{C}$ with values in $[-\infty,0]$.

Finally, $\mathcal{C}$ is closed in $\mathcal{M}$, being the intersection of the closed
half-spaces $\{Q\mid Q_{\alpha\beta}\ge0\}$ over the finitely many pairs $\alpha\neq\beta$ with the
closed linear subspace $\{Q\mid Q\one=0\}$. The set $\mathcal{F}=\mathcal{C}\cap\ell^{-1}\bigl([\log p,0]\bigr)$
is the intersection of $\mathcal{C}$ with the preimage of a closed subset of $[-\infty,0]$
under a continuous map on $\mathcal{C}$, hence closed in $\mathcal{C}$ and therefore closed in
$\mathcal{M}$.
\end{proof}
\begin{remark}[Nonconvexity of the likelihood constraint]
The map $Q\mapsto\log[e^{tQ}]_{xy}$ need not be concave on the generator cone. Consequently the
likelihood superlevel set in \eqref{eq-opt} need not be convex. The existence result below does
not assert uniqueness or global convergence of a numerical local optimization method.
\end{remark}
\begin{thm}[Existence of a minimizer]\label{thm-exist}
Assume that $\Gamma=V\cup E$ is finite and connected, that \eqref{eq-unimodular} holds, that
$t_k>0$ for every $k$, and that the feasible set $\mathcal{F}$ is nonempty. Then problem
\eqref{eq-opt} attains its minimum. There exists $Q^{\star}\in\mathcal{F}$ with
$R_{Q^{\star}}\le R_Q$ for every $Q\in\mathcal{F}$. Moreover $Q^{\star}$ is the generator of a
continuous-time Markov process on $\Gamma$, its semigroup satisfies
$[e^{t_kQ^{\star}}]_{x_ky_k}>0$ for every $k$, and
$\norm{Q^{\star}}_{1,1}\le R_{Q^{\star}}$.
\end{thm}

\begin{proof}
The space $\mathcal{M}$ is finite dimensional, of dimension $\abs S+n$, and we work throughout
inside it.

\emph{Step 1. The feasible set is closed.} This is Lemma~\ref{lem-cont}.

\emph{Step 2. The objective is continuous and coercive.} By Lemma~\ref{lem-Rnorm}, $Q\mapsto R_Q$
is a norm on $\mathcal{M}$, hence continuous, and satisfies $R_Q\ge\kappa\norm{Q}_{\mathrm{HS}}$
with $\kappa=\min\{an^{-1},n^{-1/2}\}>0$.

\emph{Step 3. Reduction to a compact set.} By hypothesis there exists $Q_0\in\mathcal{F}$. Put
$\rho=R_{Q_0}<\infty$ and
\[
   \mathcal{K}=\mathcal{F}\cap\{Q\in\mathcal{M}\mid R_Q\le\rho\}.
\]
The set $\mathcal{K}$ is nonempty, since $Q_0\in\mathcal{K}$. It is closed, being the
intersection of the closed set $\mathcal{F}$ from Step 1 with the sublevel set of the
continuous function $R$, which is closed. It is bounded, because $Q\in\mathcal{K}$ implies
$\kappa\norm{Q}_{\mathrm{HS}}\le R_Q\le\rho$, so $\norm{Q}_{\mathrm{HS}}\le\rho/\kappa$. A
closed and bounded subset of the finite-dimensional normed space $\mathcal{M}$ is compact by
the Heine--Borel theorem.

\emph{Step 4. Attainment on $\mathcal{K}$.} The function $R$ is continuous on the nonempty
compact set $\mathcal{K}$, so by the extreme value theorem it attains its minimum on
$\mathcal{K}$ at some $Q^{\star}\in\mathcal{K}\subset\mathcal{F}$.

\emph{Step 5. The matrix $Q^{\star}$ is optimal over all of $\mathcal{F}$.} Let $Q\in\mathcal{F}$ be
arbitrary. If $R_Q\le\rho$ then $Q\in\mathcal{K}$ and $R_{Q^{\star}}\le R_Q$ by Step 4. If
instead $R_Q>\rho$, then since $Q_0\in\mathcal{K}$ we have
$R_{Q^{\star}}\le R_{Q_0}=\rho<R_Q$. In both cases $R_{Q^{\star}}\le R_Q$, so $Q^{\star}$
solves \eqref{eq-opt}.

\emph{Step 6. The minimizer is a bona fide generator.} Since $Q^{\star}\in\mathcal{F}\subset\mathcal{C}$,
it satisfies $Q^{\star}_{\alpha\beta}\ge0$ for $\alpha\neq\beta$ and $Q^{\star}\one=0$. By
Theorem~\ref{thm-kato} the semigroup $e^{tQ^{\star}}$ is positivity preserving for every
$t\ge0$, and by the computation in Lemma~\ref{lem-cont} its rows sum to $1$, so $e^{tQ^{\star}}$
is a stochastic matrix for every $t\ge0$ and $Q^{\star}$ generates a continuous-time Markov
process on $\Gamma$. Feasibility gives $\ell(Q^{\star})\ge\log p>-\infty$, since every summand
of $\ell$ is at most $0$, no summand can equal $-\infty$, so
$[e^{t_kQ^{\star}}]_{x_ky_k}>0$ for every $k$. Finally $\norm{Q^{\star}}_{1,1}\le R_{Q^{\star}}$
by Theorem~\ref{thm-upper}.
\end{proof}

\begin{remark}[Feasibility is checkable]\label{rem-feasible}
The hypothesis $\mathcal{F}\neq\emptyset$ can be verified directly. Let $Q_1\in\mathcal{M}$ be
the generator with unit rate across every incidence pair, that is $(Q_1)_{\alpha\beta}=1$ for
$(\alpha,\beta)\in S$ and $(Q_1)_{\alpha\alpha}=-\sum_{\beta\neq\alpha}(Q_1)_{\alpha\beta}$.
Then $Q_1\in\mathcal{C}$ by construction. Since $\Gamma=V\cup E$ with the incidence relation is
connected whenever $G$ is connected, $Q_1$ is irreducible, so $e^{tQ_1}$ has strictly positive
entries for every $t>0$, and therefore $\ell(Q_1)>-\infty$. Consequently
$\mathcal{F}\neq\emptyset$ for every likelihood level $p$ with $\log p\le\ell(Q_1)$.
\end{remark}

The estimator selects, among the generators compatible with the endpoint observations at the
prescribed likelihood level, one of smallest frame regularization, and simultaneously controls
the induced operator norm through $\norm{Q^{\star}}_{1,1}\le R_{Q^{\star}}$. The geometry of
the graph enters the estimation through the Dirac operator, its eigenfunctions, and the
associated Parseval frame.

\section{Stability of the estimated kernel}
\label{sec-stability}

The regularizer also controls the error of the predicted kernel. We state the estimate using the
regularizer of the estimated generator.

For $t\ge0$ define
\[
\phi_t(K)
=
\begin{cases}
t & K=0,\\[2mm]
\dfrac{e^{Kt}-1}{K} & K>0.
\end{cases}
\]

\begin{lemma}\label{lem-monotone}
For fixed $t>0$, the map $K\mapsto\phi_t(K)$ is increasing on $[0,\infty)$.
\end{lemma}

\begin{proof}
For $K>0$, the numerator of the derivative of $(e^{Kt}-1)/K$ is
\[
g(Kt)=e^{Kt}(Kt-1)+1.
\]
Since $g(0)=0$ and $g'(s)=se^s>0$ for $s>0$, the derivative is positive on $(0,\infty)$.
The value at $K=0$ is the continuous limit
$
\lim_{K\downarrow0}\frac{e^{Kt}-1}{K}=t.$
\end{proof}

\begin{thm}\label{thm-stability}
Let $Q,\widehat Q\in\mathcal{M}$ be conservative generators and let $p_0,\tilde p_0$ be
probability row vectors on $\Gamma$ with
$\norm{p_0-\tilde p_0}_1\le\delta$. Put
$
\epsilon=\norm{Q-\widehat Q}_{\infty,\infty}.
$
Then for every $t\ge0$ and for each $A\in\{Q,\widehat Q\}$,
\begin{equation}\label{stability}
\norm{p_0e^{tQ}-\tilde p_0e^{t\widehat Q}}_1
\le
\delta e^{R_A t}
+
\epsilon\,\phi_t(R_A).
\end{equation}
\end{thm}

\begin{proof}
Write
\[
p(t)=p_0e^{tQ},
\qquad
\tilde p(t)=\tilde p_0e^{t\widehat Q},
\qquad
\eta(t)=\norm{p(t)-\tilde p(t)}_1.
\]
For a row vector $v$ and a matrix $A$, we have
$
\norm{vA}_1\le\norm{v}_1\norm{A}_{\infty,\infty}.
$
Using
\[
p'-\tilde p'
=
(p-\tilde p)Q+\tilde p(Q-\widehat Q)
\]
and $\norm{\tilde p(t)}_1=1$ gives
$
D^+\eta(t)
\le
\norm{Q}_{\infty,\infty}\eta(t)+\epsilon.
$
For right mulplication on the probability row vector, Gr\"onwall's inequality \cite{gronwall1919note} therefore yields
\[
\eta(t)
\le
\delta e^{\norm{Q}_{\infty,\infty}t}
+
\epsilon\,\phi_t(\norm{Q}_{\infty,\infty}).
\]
The alternative decomposition $
p'-\tilde p'
=
(p-\tilde p)\widehat Q+p(Q-\widehat Q)
$
gives the same estimate with $\norm{\widehat Q}_{\infty,\infty}$ in place of
$\norm{Q}_{\infty,\infty}$. By Theorem~\ref{thm-upper},
\[
\norm{A}_{\infty,\infty}\le R_A
\qquad\text{for }A\in\{Q,\widehat Q\}.
\]
The exponential term and $\phi_t$ are increasing in their nonnegative argument, the latter by
Lemma~\ref{lem-monotone}. This proves \eqref{stability} for both choices of $A$.
\end{proof}

\begin{remark}
When $\widehat Q$ is the fitted generator, the choice $A=\widehat Q$ gives a stability constant
computed directly from its frame coefficients through Lemma~\ref{lem-trace}.
\end{remark}
\section{Numerical validation of a logistic birth and death process}
\label{sec-numerics}

We carry the framework of Sections~\ref{sec:suff}--\ref{sec-existence} through a concrete
example, checking endpoint recovery, the regularized program and its Markov constraints, the
bound $\norm{Q}_{1,1}\le R_Q$, and Theorem~\ref{thm-stability}. All reported numbers come from
the code in \cite{BoseCode2026} with random seed $123$.

\subsection{The model on the augmented state space}
The example is a birth and death process augmented with transition states. A state $e_i$ is
placed on each edge $(i,i{+}1)$, so that every birth or death has a holding time, and the
competing rates $\kappa_L,\kappa_R$ decide whether it completes or reverts. The chain has state
space $\Gamma=V\cup E$, and the edge states are never observed at the endpoints.

\begin{figure}[!htbp]
  \centering
  \begin{minipage}[b]{0.49\textwidth}
    \centering
    \includegraphics{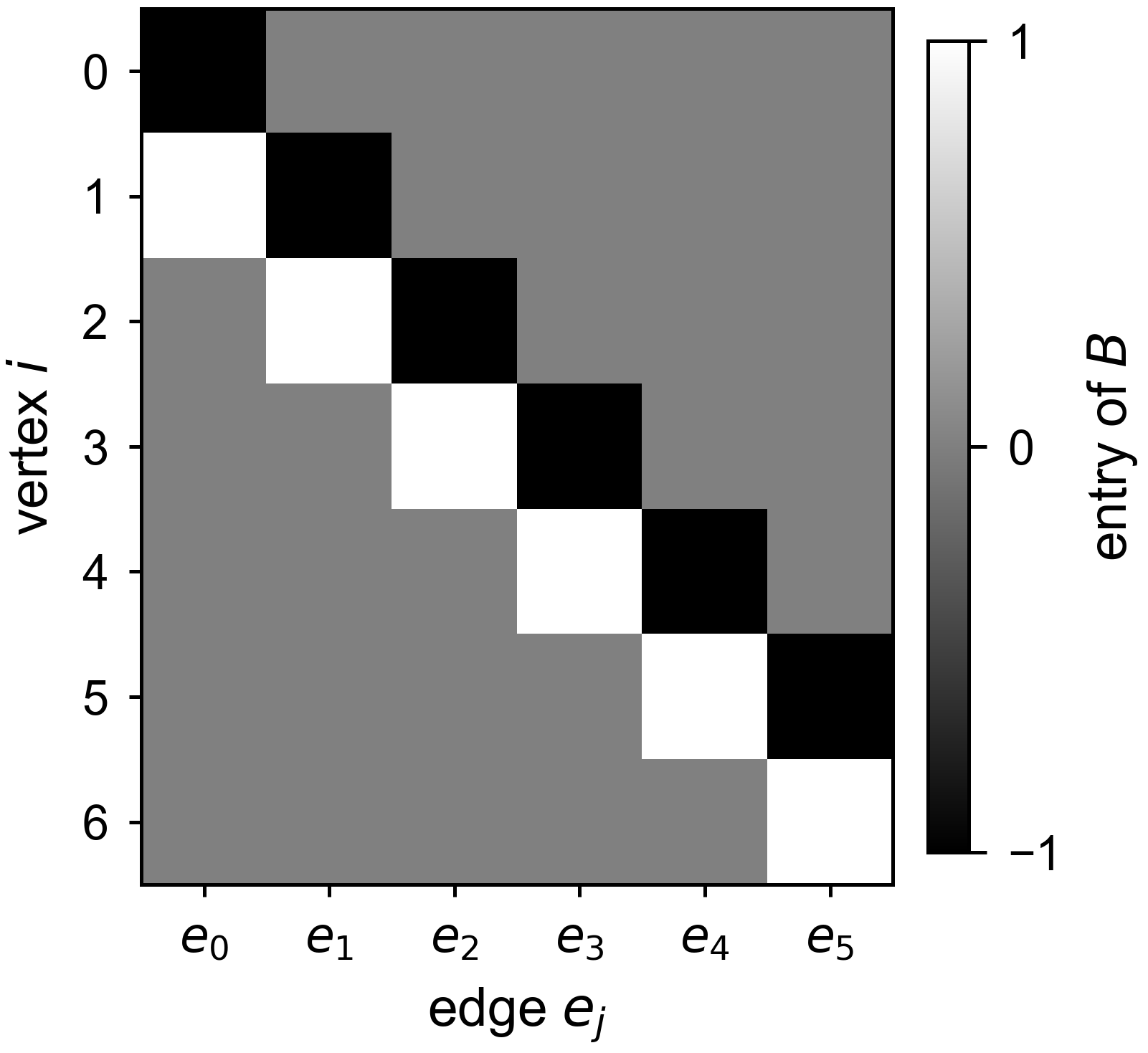}\\[2pt]
    {\small (a)}
  \end{minipage}\hfill
  \begin{minipage}[b]{0.49\textwidth}
    \centering
    \includegraphics{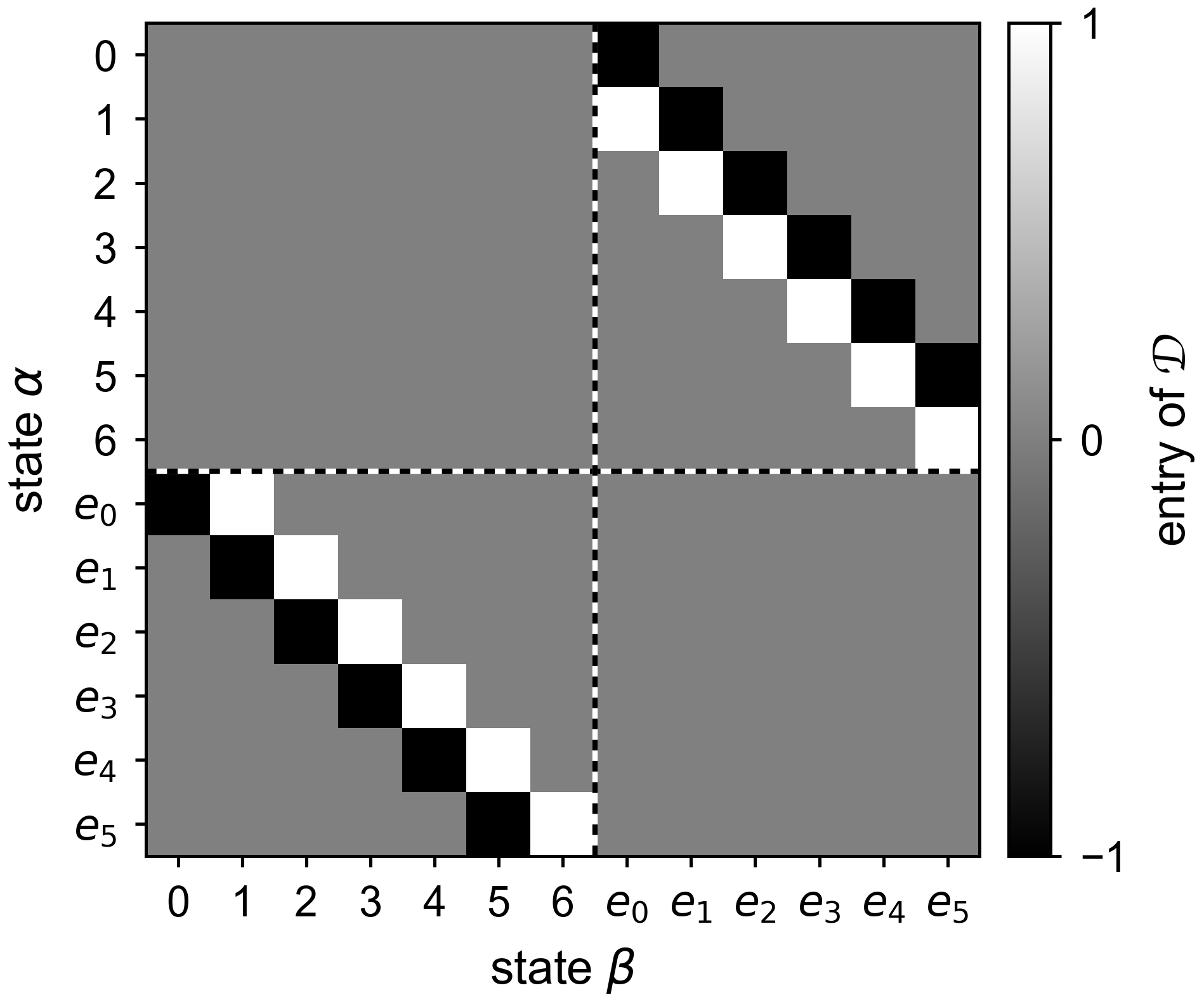}\\[2pt]
    {\small (b)}
  \end{minipage}
  \caption{(a) The oriented incidence matrix $B$. (b) The incidence Dirac operator $\cD$, whose
    nonzero entries are exactly the incident pairs and have modulus one. Black is $-1$, mid-gray
    is $0$ and white is $+1$. The dashed lines separate the vertex block from the edge block.}
  \label{fig-matrices}
\end{figure}

\begin{figure}[!htbp]
  \centering
  \begin{minipage}[b]{0.49\textwidth}
    \centering
    \includegraphics{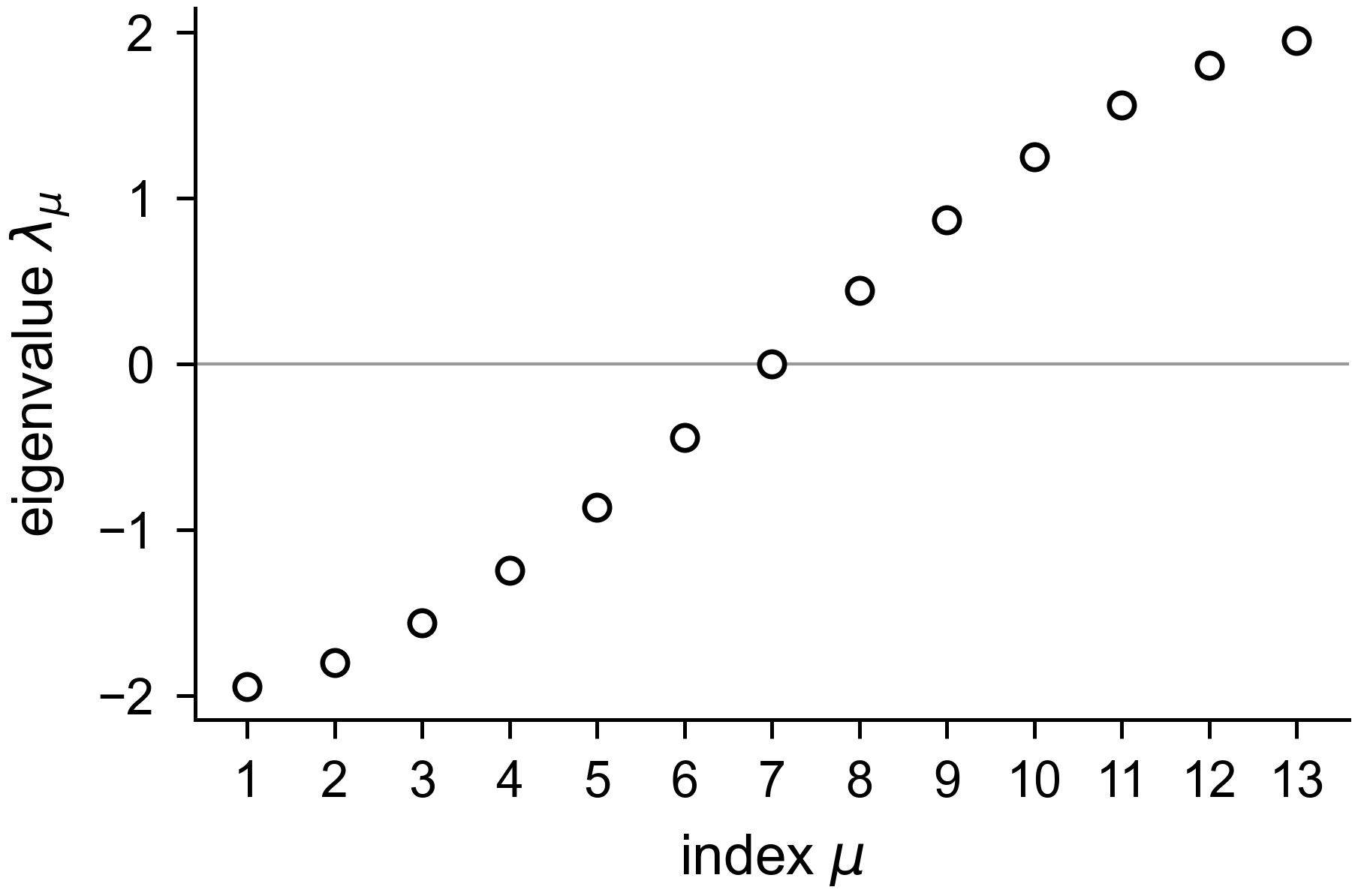}\\[2pt]
    {\small (a)}
  \end{minipage}\hfill
  \begin{minipage}[b]{0.49\textwidth}
    \centering
    \includegraphics{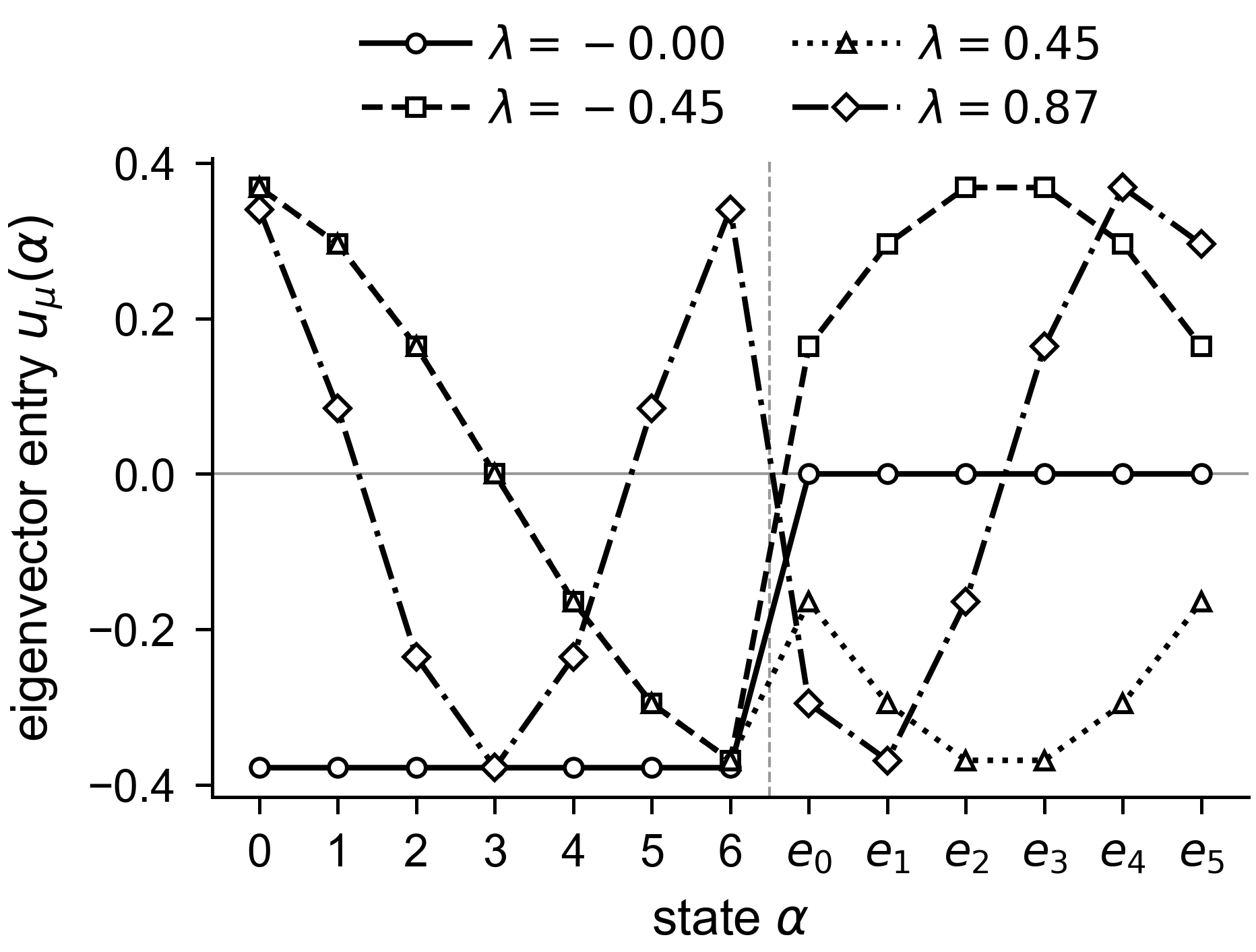}\\[2pt]
    {\small (b)}
  \end{minipage}
  \caption{Spectral data of $\cD$. (a) The eigenvalues $\lambda_\mu$ in increasing order. The
    spectrum is symmetric about zero and contains one harmonic mode. (b) The four eigenvectors
    $u_\mu$ of smallest $\abs{\lambda_\mu}$, which enter the multipliers
    $M_\mu=\diag(u_\mu)$. The dashed vertical line separates vertex states from edge states.}
  \label{fig-spectrumD}
\end{figure}

Fix a population ladder $V=\{0,1,\dots,K\}$ with $K=6$ and edges $E=\{e_0,\dots,e_{K-1}\}$,
$e_i=(i,i{+}1)$, so that $\Gamma$ has $n=\abs V+\abs E=13$ states. The incidence matrix
$B\in\bR^{\abs V\times\abs E}$ and the incidence Dirac operator
\[
  \cD=\begin{pmatrix}0 & B\\ B^{*} & 0\end{pmatrix}\in\bR^{n\times n}
\]
are shown in Figure~\ref{fig-matrices}. The graph is simple, so the entries of $B$ lie in
$\{0,\pm1\}$ and $\abs{\cD_{\alpha\beta}}=1$ on the incidence support, which is the normalization
required in Lemma~\ref{lem-frame}. The spectral decomposition of the real symmetric matrix
$\cD$, shown in Figure~\ref{fig-spectrumD}, is computed with standard symmetric eigenvalue
methods \cite{Parlett1998}. Here $\abs S=24$, so $\dim\mathcal{M}=\abs S+n=37$, while the frame
$\{G_{\mu\nu}\}\cup\{M_\lambda\}$ has $n^{2}+n=182$ elements and is substantially overcomplete,
and $a=\norm{\val(\Gamma)}_\infty=2$.

\begin{figure}[!htbp]
  \centering
  \includegraphics{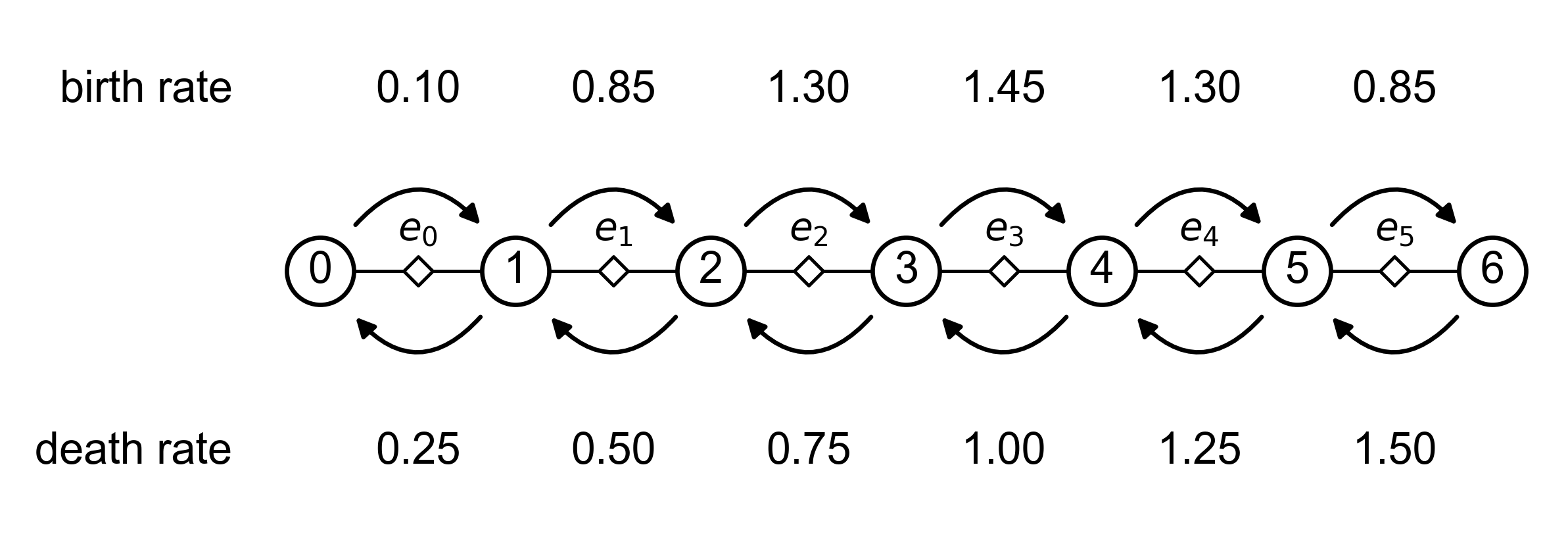}
  \caption{The augmented ladder on $\Gamma=V\cup E$. Circles are the population states
    $0,\dots,6$ and diamonds the latent edge states $e_0,\dots,e_5$. Arrows above the ladder are
    births and arrows below are deaths. The number next to each arrow is the rate
    $Q^\star[i,e_i]$ or $Q^\star[i,e_{i-1}]$ at which the chain leaves $i$ for the adjacent
    edge state, from which it moves to either endpoint at rate $\kappa_L=\kappa_R=2$.}
  \label{fig-ladder}
\end{figure}

On $\Gamma$ we place the logistic generator $Q_\theta$ with
$\theta=(r,d,a_0,\kappa_L,\kappa_R)$,
\[
  \begin{aligned}
  Q_\theta[i,\,e_i] &= a_0 + r\,i\!\left(1-\tfrac{i}{K}\right), & &0\le i<K
      &&\text{(logistic birth),}\\
  Q_\theta[i,\,e_{i-1}] &= d\,i, & &1\le i\le K &&\text{(linear death),}\\
  Q_\theta[e_i,\,i] = \kappa_L,\quad Q_\theta[e_i,\,i{+}1] &= \kappa_R, & &0\le i<K
      &&\text{(edge relaxation),}
  \end{aligned}
\]
with the diagonal fixed by conservativity. Births are fastest at intermediate populations and are
throttled as $i\to K$, while deaths scale linearly with the current population. The reference
parameters are
\[
  \theta^{\star}=(0.90,\,0.25,\,0.10,\,2.00,\,2.00),\qquad Q^{\star}=Q_{\theta^{\star}} ,
\]
and Figure~\ref{fig-ladder} shows the resulting birth and death rates. The parametric form is
used only to generate the data. The estimator ranges over the full $24$-dimensional set of
graph-supported conservative generators and is given no knowledge of this five-parameter family.

\subsection{Endpoint data and the regularized estimator}
\begin{figure}[!htbp]
  \centering
  \includegraphics{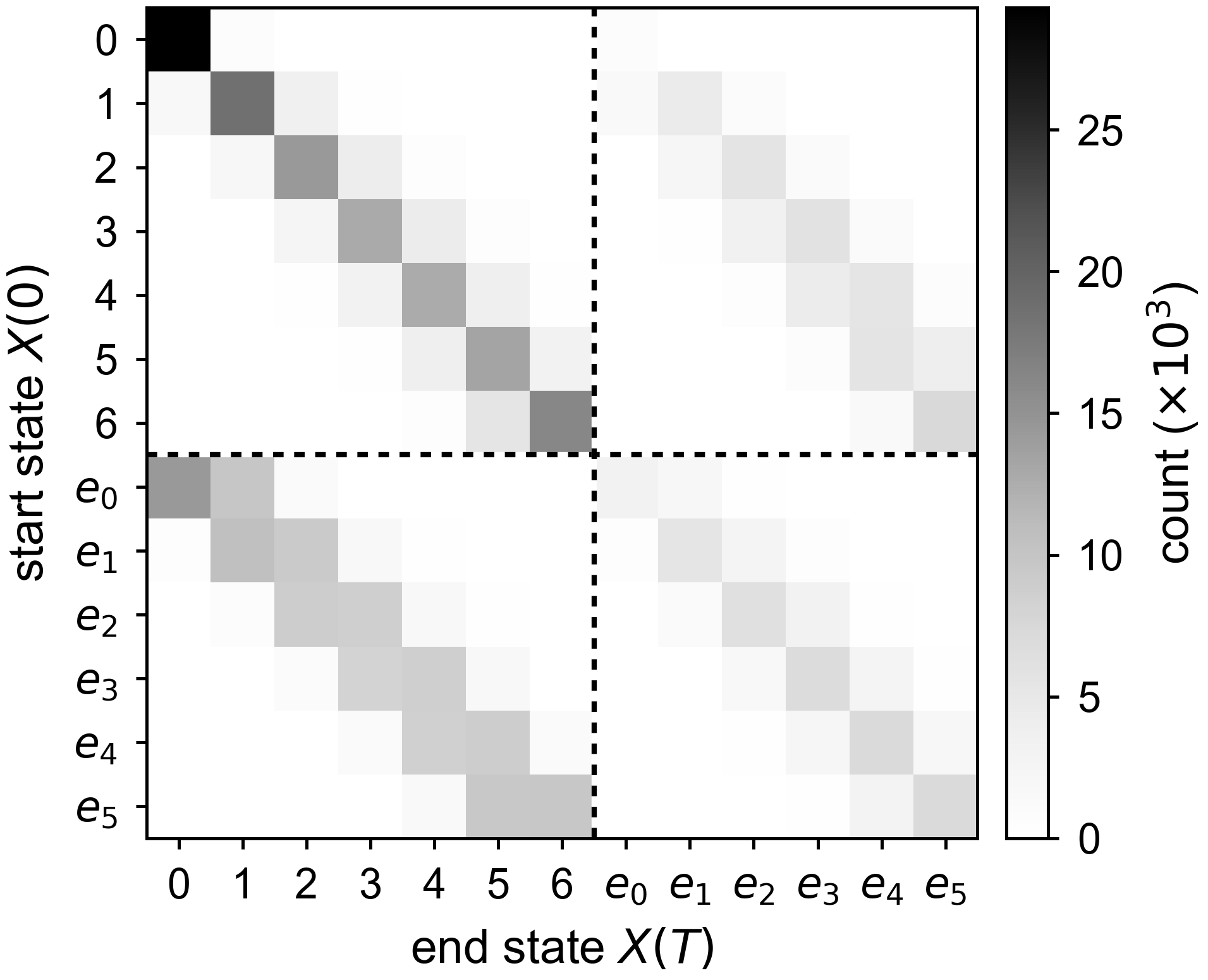}
  \caption{Empirical endpoint counts over both horizons, $N=400\,000$. Rows index start states
    and columns index end states. The dashed lines separate the vertex block from the edge
    block.}
  \label{fig-counts}
\end{figure}

We draw $200\,000$ endpoint pairs at each horizon $T\in\{0.5,1.0\}$, for a total of
$N=400\,000$. Starts are uniform on $\Gamma$, endpoints are sampled from the corresponding row of
$e^{TQ^\star}$, and the intermediate trajectories are discarded. Figure~\ref{fig-counts} shows
the aggregated counts.

To choose the level in \eqref{eq-opt}, we maximize
$\ell(Q)=\sum_k\log[e^{t_kQ}]_{x_ky_k}$ over $\mathcal{C}$ in log-rate coordinates with
L-BFGS-B from several starts. The best value returned is
\[
\ell_{\mathrm{fit}}=-569\,631.06,
\]
with gradient norm $3.4\times10^{-4}$. We set
\[
\log p
=
\ell_{\mathrm{fit}}-\tfrac12\chi^2_{\abs S,0.95}
=
-569\,649.26.
\]
The chi-square quantile serves only to select a likelihood level, and no coverage statement is
made. At this level
\[
2\bigl(\ell_{\mathrm{fit}}-\ell(Q^\star)\bigr)=14.52
<
\chi^2_{24,0.95}=36.42,
\]
so $Q^\star$ is feasible and Theorem~\ref{thm-exist} applies with a nonempty feasible set.

The program is solved in the exact epigraph form
\[
  \min\ \sum_{\mu,\nu}w_{\mu\nu}t_{\mu\nu}+\sum_{\lambda}w_\lambda s_\lambda
  \quad\text{subject to}\quad t_{\mu\nu}\ge\abs{c_{\mu\nu}},\quad s_\lambda\ge\abs{d_\lambda},
\]
with $w_{\mu\nu}=a\norm{u_\mu}_\infty\norm{u_\nu}_\infty$ and
$w_\lambda=\norm{u_\lambda}_\infty$, so the absolute values in $R_Q$ are represented exactly.
The coefficients are computed with the trace maps of Lemma~\ref{lem-trace}, the Markov
constraints are those of \eqref{eq-opt}, and the gradient of the likelihood uses the Fr\'echet
derivative of the matrix exponential. Started from the likelihood maximizer, from the unit-rate
generator of Remark~\ref{rem-feasible}, and from $Q^\star$, the solver returns
$R_{\widehat Q}=21.548341$ in all three cases, with spread $9.05\times10^{-12}$. The likelihood
constraint is active at the solution, with $\ell(\widehat Q)-\log p=-7.0\times10^{-10}$, and the
regularizer lies below its value $R_{Q^\star}=21.969216$ at the reference generator.

\subsection{Verification of the constraints and accuracy}
All off-diagonal entries of $\widehat Q$ are nonnegative and its largest absolute row sum is
$2.22\times10^{-16}$. For $t\in\{0.25,0.5,1,2,5\}$, the smallest entry of
$e^{t\widehat Q}$ is $6.27\times10^{-16}$ and its row sums differ from one by at most
$1.33\times10^{-15}$. Thus $\widehat Q$ generates a Markov semigroup to machine precision.

The norms are $\norm{\widehat Q}_{1,1}=6.3914$ and
$\norm{\widehat Q}_{\infty,\infty}=7.9601$, both below $R_{\widehat Q}=21.548341$, while
Lemma~\ref{lem-Rnorm} gives
$R_{\widehat Q}\ge\kappa\norm{\widehat Q}_{\mathrm{HS}}=2.0193$ with
$\kappa=\min\{a/n,n^{-1/2}\}=2/13$.

\begin{figure}[!htbp]
  \centering
  \begin{minipage}[b]{0.49\textwidth}
    \centering
    \includegraphics{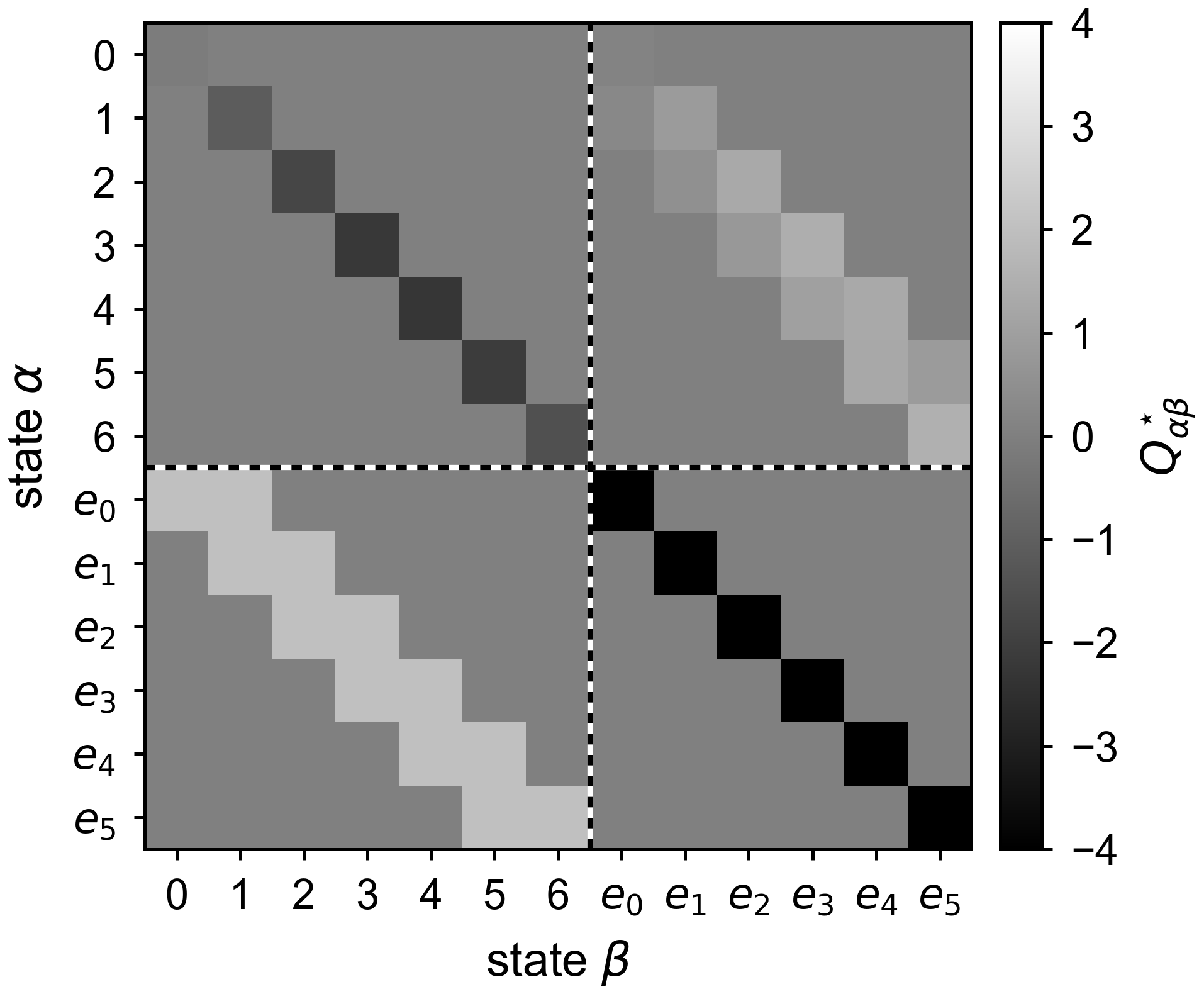}\\[2pt]
    {\small (a)}
  \end{minipage}\hfill
  \begin{minipage}[b]{0.49\textwidth}
    \centering
    \includegraphics{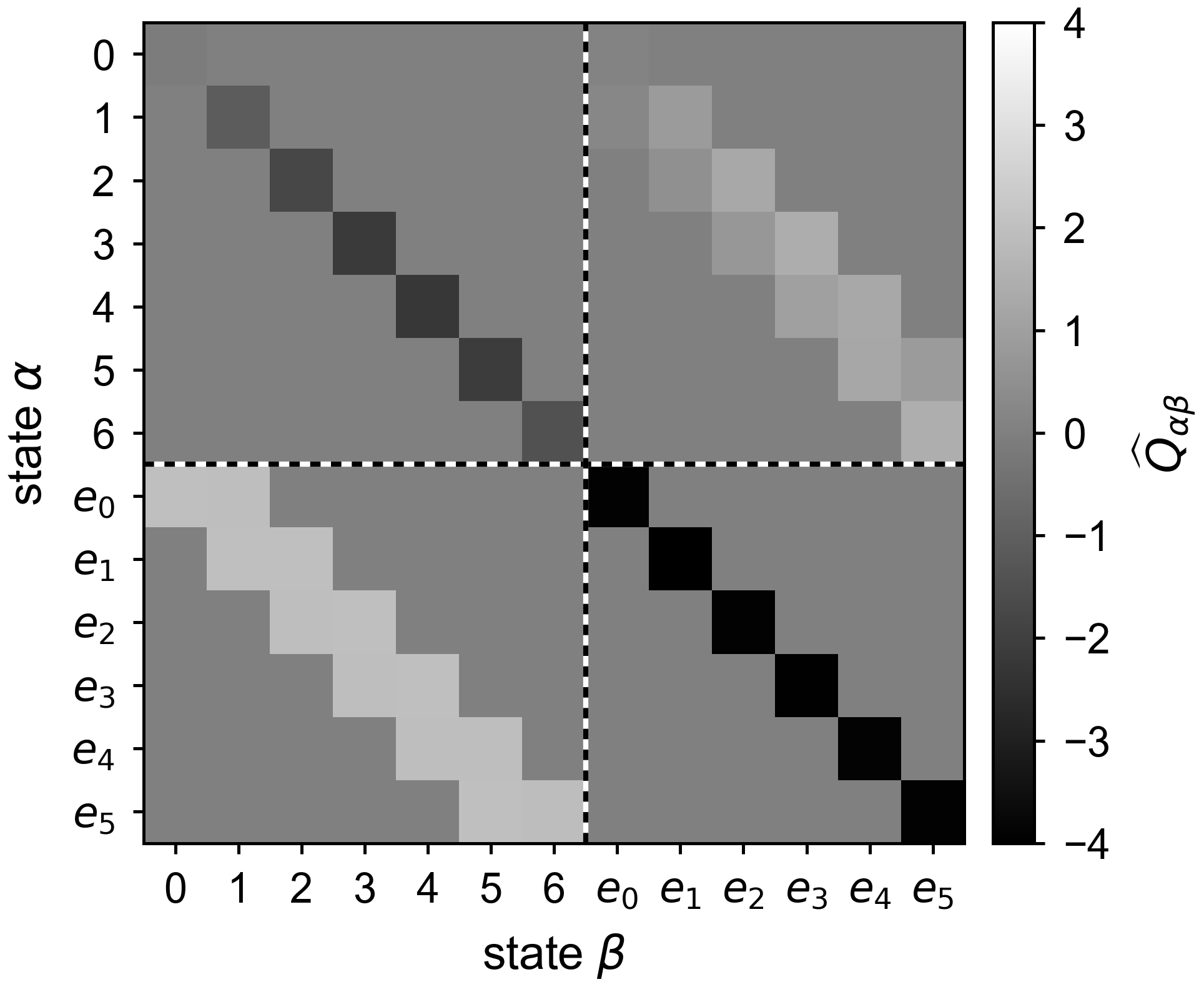}\\[2pt]
    {\small (b)}
  \end{minipage}

  \vspace{6pt}
  \includegraphics{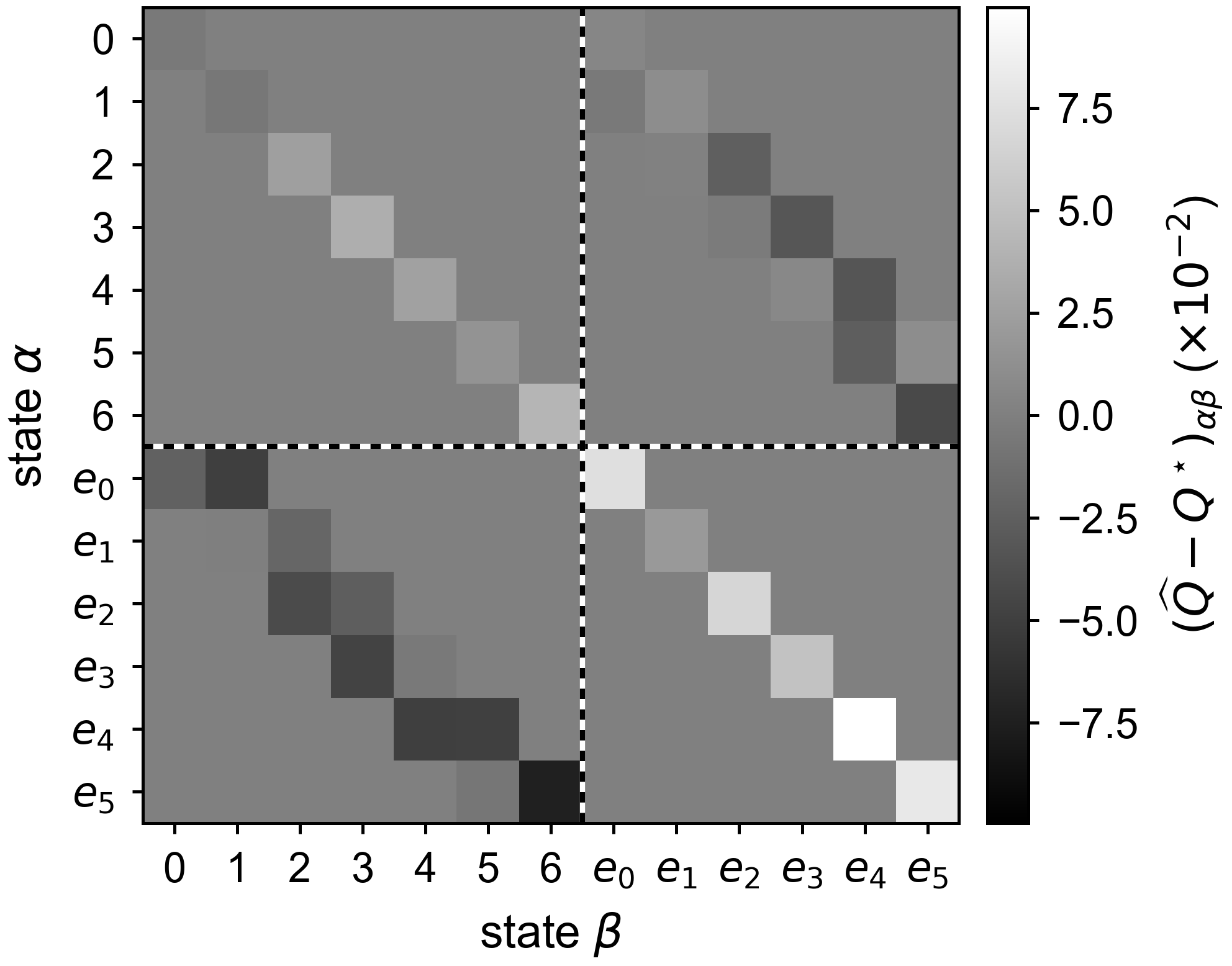}\\[2pt]
  {\small (c)}
  \caption{Generator recovery. (a) The reference generator $Q^\star$ and (b) the estimate
    $\widehat Q$, on a common gray scale. (c) The signed error $\widehat Q-Q^\star$ on a
    magnified scale. Darker is more negative. The dashed lines separate the vertex block from
    the edge block.}
  \label{fig-recovery}
\end{figure}

Figure~\ref{fig-recovery} compares $\widehat Q$ with $Q^\star$. The relative errors are
\[
\frac{\norm{\widehat Q-Q^\star}_F}{\norm{Q^\star}_F}=1.81\times10^{-2},\qquad
\frac{\norm{\widehat Q-Q^\star}_{1,1}}{\norm{Q^\star}_{1,1}}=2.42\times10^{-2},\qquad
\frac{\norm{\widehat Q-Q^\star}_{\infty,\infty}}{\norm{Q^\star}_{\infty,\infty}}=2.49\times10^{-2},
\]
the corresponding absolute $(1,1)$ and $(\infty,\infty)$ errors are $0.1586$ and $0.1990$, and
the largest entrywise error is $0.0995$. Both generators lie in $\mathcal M$, so the error is
supported on the incidence pairs. The transition kernels generated by $\widehat Q$ and
$Q^\star$ differ entrywise by at most $5.16\times10^{-3}$ at $t=0.5$ and $3.58\times10^{-3}$
at $t=1.0$.

\subsection{The regularizer and the spectrum of the estimate}
\begin{figure}[!htbp]
  \centering
  \begin{minipage}[b]{0.49\textwidth}
    \centering
    \includegraphics{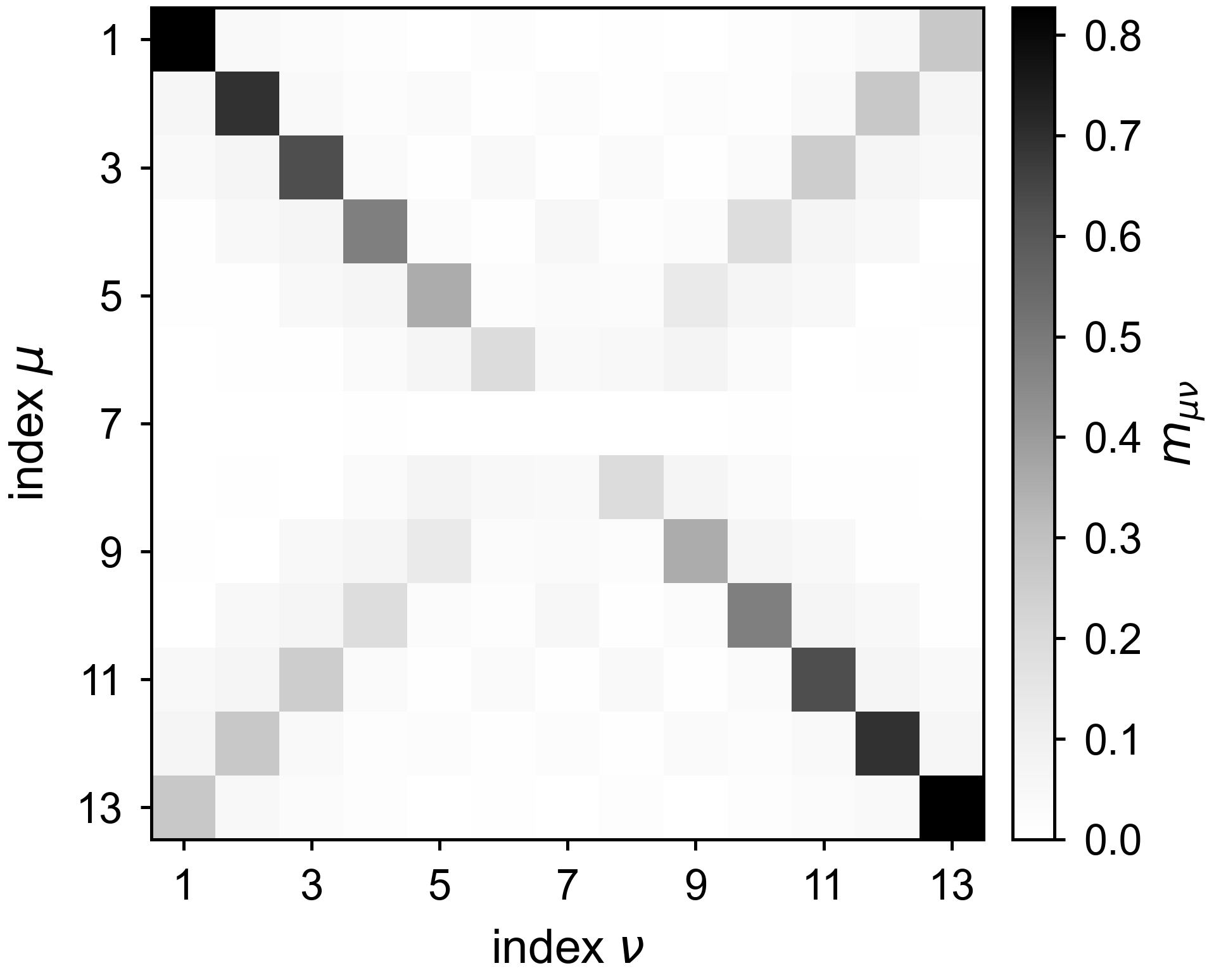}\\[2pt]
    {\small (a)}
  \end{minipage}\hfill
  \begin{minipage}[b]{0.49\textwidth}
    \centering
    \includegraphics{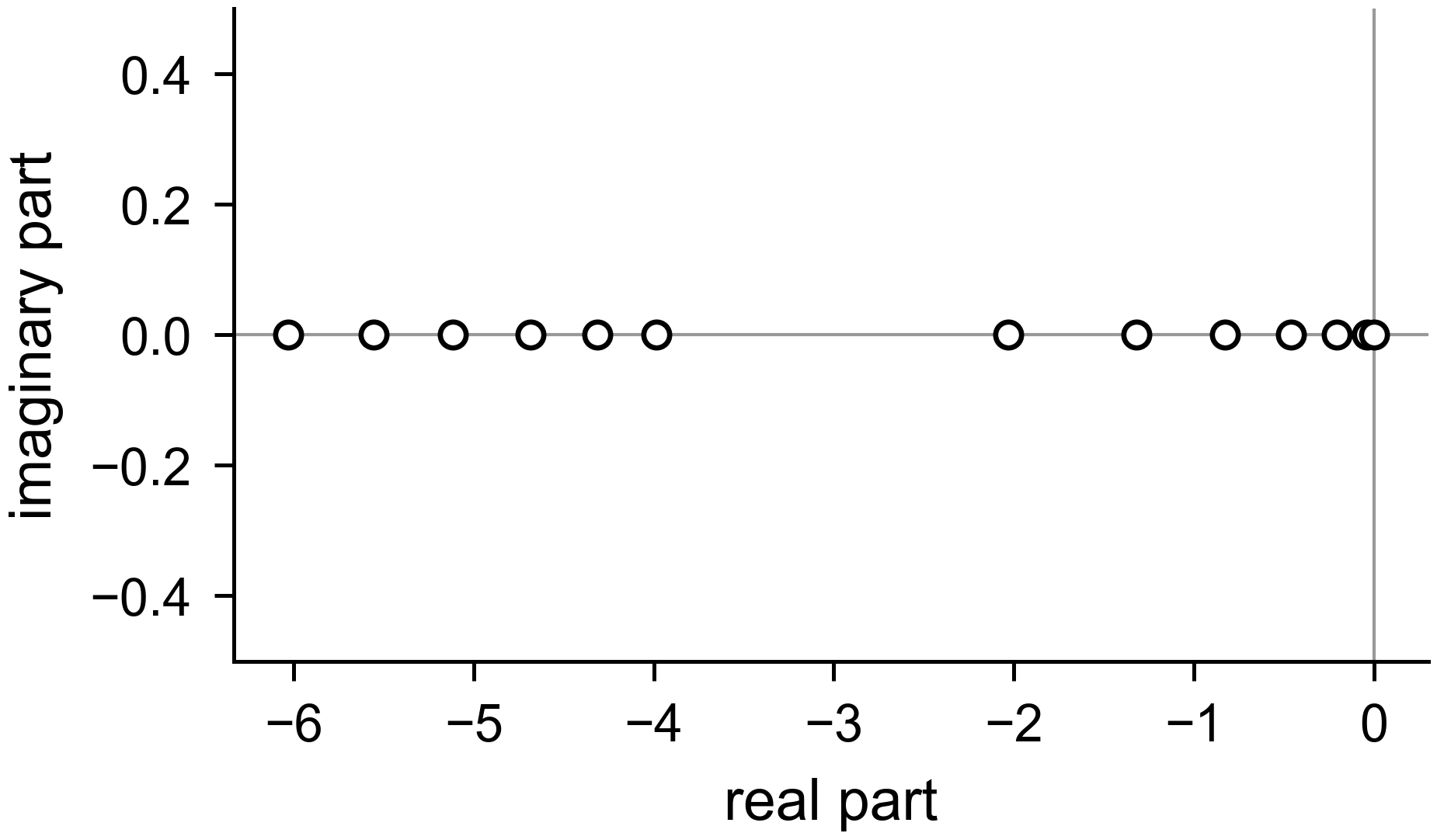}\\[2pt]
    {\small (b)}
  \end{minipage}
  \caption{(a) Regularizer content $m_{\mu\nu}$, with one-based indices and white for zero. The
    main diagonal $\mu=\nu$ and its chiral reflection $\mu+\nu=n+1$ carry $70.2\%$ of the
    off-diagonal total. (b) The eigenvalues of $\widehat Q$ in the complex plane. All are real,
    and the spectral gap is $0.0382$.}
  \label{fig-regspec}
\end{figure}

With $a=\norm{\cD}_{1,1}$ and the trace coefficients of Lemma~\ref{lem-trace},
\[
  R_{\widehat Q}
  = a\sum_{\mu,\nu}\abs{c_{\mu\nu}}\,\norm{u_\mu}_\infty\norm{u_\nu}_\infty
    +\sum_{\lambda}\abs{d_\lambda}\,\norm{u_\lambda}_\infty
  = 21.548341 ,
\]
with off-diagonal contribution $12.329$ and diagonal contribution $9.220$.
Figure~\ref{fig-regspec}(a) shows the off-diagonal content
$m_{\mu\nu}=a\abs{c_{\mu\nu}}\norm{u_\mu}_\infty\norm{u_\nu}_\infty$, and
Figure~\ref{fig-regspec}(b) shows the spectrum of $\widehat Q$.

The pattern in Figure~\ref{fig-regspec}(a) reflects the chiral structure of $\cD$. With
$\chi=\diag(I_V,-I_E)$, one has $\chi\cD\chi=-\cD$ and $\cD\chi=-\chi\cD$. Since $\chi$
commutes with diagonal operators and $M_{\chi u}=\chi M_u$, the one-based partners
$\mu'=n+1-\mu$ and $\nu'=n+1-\nu$ satisfy
\[
G_{\mu'\nu'}
=
M_{\chi u_\nu}\cD M_{\chi u_\mu}
=
\chi M_\nu\cD\chi M_\mu
=
-G_{\mu\nu}
\]
for paired eigenvectors $u_{\mu'}=\chi u_\mu$ and $u_{\nu'}=\chi u_\nu$. Since
$\norm{\chi u}_\infty=\norm u_\infty$, it follows that $m_{\mu'\nu'}=m_{\mu\nu}$, and the
computed content has this symmetry to machine precision. The main diagonal $\mu=\nu$ and its
reflection $\mu+\nu=n+1$ carry $70.2\%$ of the off-diagonal content. For the harmonic mode, the
kernel vector of $\cD$ is supported on the vertex block, hence $u_\mu(\alpha)u_\mu(\beta)=0$ on
the incidence support and $c_{\mu\mu}=0$. Along the main diagonal the content increases from $0$
at this mode to $0.827$ at $\abs{\lambda_\mu}=1.95$.

The spectrum of $\widehat Q$ is real. The incidence graph has $13$ nodes and $12$ edges and is a
tree, so every irreducible supported generator satisfies detailed balance, and $\widehat Q$ does
so to machine precision. Thus $\widehat Q$ is selfadjoint on $\ell^2(\pi)$ and has no
oscillatory spectral modes. The eigenvalue at zero is simple, with computed real part
$2.03\times10^{-16}$, the remaining eigenvalues reach $-6.03$, and the spectral gap is $0.0382$,
which corresponds to a half-life of $\log(2)/0.0382\approx18.2$. On graphs with cycles,
reversibility need not hold and complex eigenvalues may occur.

\section{Conclusion}
\label{sec-conclusion}

We developed a maximum likelihood framework for finite-state continuous-time Markov processes on
an augmented vertex-edge state space. For complete trajectories, the skeleton limit gives the
classical sojourn-jump likelihood and Albert's estimator. For endpoint-only observations, the
likelihood has a finite supremum and can fail to attain it. At a common horizon with the same
empirical endpoint law for at least two observed start states, diverging generators approach the
Gibbs upper bound, while attainment would force two rows of a matrix exponential to coincide.

The incidence Dirac operator fixes the graph-supported generator class and yields the Parseval
frame $G_{\mu\nu}=M_\nu\cD M_\mu$ together with $\{M_\lambda\}$. Its trace coefficients define
$R_Q$, which satisfies $\norm{Q}_{p,p}\le R_Q$ for $p\in\{1,\infty\}$ and dominates a fixed
multiple of $\norm{Q}_{\mathrm{HS}}$. Thus the constrained estimator exists whenever its closed
likelihood superlevel set is nonempty. Kato's inequality identifies off-diagonal nonnegativity
with positivity preservation of the semigroup.

In the synthetic logistic birth and death example, the frame identities and Markov constraints
hold to the reported numerical precision, the three starts return the same regularizer value to
the stated tolerance, and the fitted transition kernels reproduce the endpoint law at both
horizons. The stability estimate can use $R_{\widehat Q}$ computed from the fitted frame
coefficients. A further question is how this kernel stability propagates to reconstructed bridge
laws under $Q^\star$ and $\widehat Q$.
\bibliographystyle{amsplain}
\bibliography{references_paper1}

\end{document}